\documentclass[11pt]{amsart}

\usepackage{amsmath,amssymb,amsthm,mathtools,mathrsfs}
\usepackage[margin=1in]{geometry}
\usepackage[unicode,colorlinks=true,linkcolor=blue,citecolor=blue,urlcolor=blue,bookmarks=true,bookmarksnumbered=true]{hyperref}

\numberwithin{equation}{section}
\allowdisplaybreaks[4]
\theoremstyle{plain}
\newtheorem{theorem}{Theorem}[section]
\newtheorem{proposition}[theorem]{Proposition}
\newtheorem{lemma}[theorem]{Lemma}

\theoremstyle{remark}
\newtheorem{remark}[theorem]{Remark}

\newcommand{\bfe}{\mathbf{e}}
\newcommand{\OO}{\mathcal{O}}
\newcommand{\condN}{$(\mathrm{N})$}
\newcommand{\condNp}{$(\mathrm{N}^{+})$}

\DeclareMathOperator{\Tr}{Tr}
\DeclareMathOperator{\tr}{tr}
\DeclareMathOperator{\Nm}{N}
\DeclareMathOperator{\diag}{diag}
\DeclareMathOperator{\rad}{rad}
\DeclareMathOperator{\GL}{GL}
\DeclareMathOperator{\SL}{SL}

\title[Prime-Discriminant Fourier Coefficients]{Prime-Discriminant Fourier Coefficients of Siegel and Hermitian Cusp Forms on Congruence Subgroups}

\author{Tomo Narahara}
\address{Department of Mathematics, Graduate School of Science, Osaka Metropolitan University, 3-3-138 Sugimoto, Sumiyoshi-ku, Osaka 558-8585, Japan}
\email{sq25454g@st.omu.ac.jp}


\begin{document}

\begin{abstract}
We prove that full-level vector-valued Siegel and Hermitian cusp forms of degree greater than one (with odd degree in the Siegel case) are determined by their prime-discriminant Fourier coefficients, without assumptions on the weight.
We also obtain a suitable generalization to arbitrary congruence subgroups.
In particular, for Borel-type congruence subgroups, we give a sufficient condition for such cusp forms to be determined by their prime-discriminant Fourier coefficients.
\end{abstract}

\maketitle

%%%%%%%%%%%%%%%%%%%%%%%%%%%%%%%%%%%%%%%%%%%%%%%%%%%%%%%%%%%%%%%%%%%%%%%%%%%%%%%%
\section{Introduction}\label{sec:intro}

Determining a modular form from a subset of its Fourier coefficients is a classical problem in the theory of automorphic forms.
This problem has been studied extensively for Siegel and Hermitian modular forms.
Generalizing Zagier's method~\cite[p.~387]{Zagier81}, Yamana~\cite[Theorems~2, 3]{Yamana09} proved that full-level scalar-valued modular forms of positive weight and degree greater than one on classical tube domains are determined by their primitive Fourier coefficients, and also treated higher levels.

Smaller subsets of Fourier coefficients can also determine a modular form.
Semi-integral matrices of size greater than one with square-free discriminant are a proper subset of the primitive ones.
Saha~\cite[Theorem~1]{Saha13} proved that full-level scalar-valued Siegel cusp forms of degree $2$ are determined by their Fourier coefficients with odd square-free discriminants.
Under suitable weight assumptions, B\"{o}cherer and Das extended this result to noncuspidal scalar-valued forms of degree $2$~\cite[Proposition~7.7]{BD18} and to vector-valued forms of higher degree, including noncuspidal forms in odd degree~\cite[Theorem~1.1]{BD22}.
They also showed that, under a suitable weight assumption, prime discriminants suffice for Siegel cusp forms of odd degree~\cite[Theorem~5.1]{BD22}.
Such nonvanishing results also have applications to Bessel models in degree $2$ and spinor $L$-functions in degree $3$ (see~\cite{BD22,Saha13}).

At higher levels, Saha and Schmidt~\cite{SS13} and Anamby~\cite{Anamby24} treated scalar-valued Siegel cusp forms of degree $2$.
For vector-valued Siegel cusp forms of higher degree, Washburn~\cite{Washburn26} generalized the results of B\"{o}cherer and Das under suitable assumptions on the weight, level, and character.
In the Hermitian case, Anamby and Das~\cite[Theorem~1]{AD19} proved the nonvanishing of Fourier coefficients with essentially square-free discriminants for scalar-valued cusp forms of degree $2$ over imaginary quadratic fields of class number $1$.

In this paper, we treat Siegel and Hermitian modular forms uniformly and study the nonvanishing of their prime-discriminant Fourier coefficients without assumptions on the weight.

Let $n\ge2$, and consider the following two cases:
\begin{align*}
\text{Case I (Siegel):}\ &K=\mathbb{Q},\quad D=4,\\
\text{Case II (Hermitian):}\ &K\text{ is an imaginary quadratic field of discriminant }{-D}.
\end{align*}
Let $\OO$ be the ring of integers of $K$, and put $K_{\mathbb{C}}=K\otimes_{\mathbb{Q}}\mathbb{C}$.
Define the full modular group by
\[
\Gamma^{(n)}(1)=
\begin{cases}
\operatorname{Sp}_{2n}(\mathbb{Z}), & \text{Case I},\\
\operatorname{SU}(n,n;\OO), & \text{Case II},
\end{cases}
\]
and let $\Gamma^{(n)}(N)$ denote the principal congruence subgroup of level $N$.
Fix a positive integer $N$ and a congruence subgroup $\Gamma$ such that $\Gamma^{(n)}(N)\subset\Gamma\subset\Gamma^{(n)}(1)$.
Let $\omega\colon\GL_n(K_{\mathbb{C}})\to\GL(V)$ be a rational representation on a finite-dimensional complex vector space $V\ne0$.
Write $M_\omega(\Gamma)$ and $S_\omega(\Gamma)$ for the spaces of $V$-valued holomorphic modular forms and cusp forms of weight $\omega$ for $\Gamma$, respectively.

Put $\bfe(x)=\exp(2\pi ix)$ for $x\in\mathbb{C}$, and write $\tr$ for the matrix trace. For $F\in M_\omega(\Gamma)$, write its Fourier expansion as
\[
F(Z)=\sum_{0\le T\in\Lambda_\Gamma}a_F(T)\bfe(\tr(TZ)),
\]
where $\Lambda_\Gamma$ is the lattice associated with $\Gamma$ (see Section~\ref{sec:hermitian-modular-forms}).
For $T\in\Lambda_\Gamma$, define its discriminant by
\[
\Delta(T)=D^{\lfloor n/2\rfloor}\det T\in N^{-n}\mathbb{Z}
\]
(see Sections~\ref{sec:hermitian-matrices} and~\ref{sec:hermitian-modular-forms}).

On a general congruence subgroup, there exist nonzero cusp forms whose prime-discriminant Fourier coefficients all vanish.
Indeed, if $G$ is a nonzero full-level Siegel cusp form of degree $n\ge2$ and $N>1$ is an integer, then every nonzero Fourier coefficient of $F(Z)=G(NZ)$ has discriminant divisible by $N^n$.
We therefore fix the valuations of the discriminant at the primes dividing $N$.

For a prime $\ell$, write $v_\ell$ for the $\ell$-adic additive valuation.
For any positive integer $m$ and $x\in\mathbb{Q}_{>0}$, define the $m$-part and the prime-to-$m$ part of $x$ by
\[
x_m=\prod_{\ell\mid m}\ell^{v_\ell(x)},\qquad x^{(m)}=x/x_m.
\]
In particular, $\Delta(T)^{(N)}$ is a positive integer coprime to $N$ for $0<T\in\Lambda_\Gamma$.
Put
\[
\mathbb{Z}[1/N]^\times_{>0}=\left\{\prod_{\ell\mid N}\ell^{e_\ell}\;\middle|\; e_\ell\in\mathbb{Z}\right\}.
\]
For $\eta\in\mathbb{Z}[1/N]^\times_{>0}$, consider the condition
\[
E_\eta(F)\colon\quad \exists 0<T\in\Lambda_\Gamma \quad\text{such that}\quad a_F(T)\ne0,\quad \Delta(T)_N=\eta.
\]
When $N=1$, $E_1(F)$ is equivalent to $F\ne0$ for $F\in S_\omega(\Gamma)$.
For $X\ge2$, define
\[
\Pi_{F,\eta}(X)=\#\left\{p\le X\;\middle|\;
\begin{array}{l}
p\text{ prime},\ p\nmid ND,\\
\exists T\in\Lambda_\Gamma,\ a_F(T)\ne0,\ \Delta(T)=\eta p
\end{array}\right\}.
\]
All asymptotic estimates are as $X\to\infty$.
Implied constants in $\ll,\gg,\asymp$ may depend on $K,n,\Gamma,N,\omega$, and any further dependence is indicated by subscripts.

\begin{theorem}\label{thm:main}
In Case~I, assume that $n$ is odd.
For any $F\in S_\omega(\Gamma)$ and $\eta\in\mathbb{Z}[1/N]^\times_{>0}$,
\[
E_\eta(F)\text{ holds}\quad\Longleftrightarrow\quad
\Pi_{F,\eta}(X)\asymp_{F,\eta}\frac{X}{\log X}.
\]
\end{theorem}

We next give a sufficient condition for $E_1(F)$ at higher levels.
For odd $N$, put $\lambda_N=\prod_{p\mid N}(\frac{\cdot}{p})$.
Let $\Gamma_B^{(n)}(N)$ be the Borel-type congruence subgroup of level $N$, and let $\vartheta$ be a character of its image under the map taking the diagonal entries of the lower-right block modulo $N\OO$.
Write $M_\omega(\Gamma_B^{(n)}(N),\vartheta)$ for the corresponding space of modular forms with character, and let $\chi_i$ be the Dirichlet character modulo $N$ obtained by restricting $\vartheta$ to the $i$-th coordinate (see Section~\ref{sec:hermitian-modular-forms}).

\begin{theorem}\label{thm:unit}
Let $N>1$ with $(N,D)=1$.
Assume that for each $1\le i\le n$, $\chi_i\lambda_N^{n-i}$ is primitive in Case~I and $\chi_i$ is primitive in Case~II.
Then $E_1(F)$ holds for every nonzero $F\in M_\omega(\Gamma_B^{(n)}(N),\vartheta)$.
\end{theorem}

Assume that $n$ is odd in Case~I, and let $F$ be a nonzero cusp form.
If $F$ is of full level or satisfies the hypotheses of Theorem~\ref{thm:unit}, then $\Pi_{F,1}(X)\asymp_F X/\log X$.
In particular, prime-discriminant Fourier coefficients determine cusp forms in these spaces.

We now give a sketch of the proofs of Theorems~\ref{thm:main} and~\ref{thm:unit}.
To prove Theorem~\ref{thm:main}, we use Fourier--Jacobi expansions and theta decompositions to reduce the problem to elliptic cusp forms.
Previous works began with a nonzero Fourier--Jacobi coefficient whose index is prime or has square-free discriminant.
They then obtained a nonzero elliptic modular form via maps of Eichler--Zagier type (see~\cite{AD19,Saha13,SS13,Washburn26}) or a suitable theta component (see~\cite{Anamby24,BD22}).
Instead, we use the Weil representation to control the adjoint content of Fourier indices (see Section~\ref{sec:fourier-jacobi-index-selection}).
This method yields a suitable nonzero theta component directly, without induction on the degree, a square-free index assumption, or maps of Eichler--Zagier type.

In Case~I with $n$ odd, or in Case~II, this argument yields an elliptic cusp form of integral weight, and~\cite[Lemma~5.2]{BD22} gives the desired lower bound.
When $n$ is even in Case~I, the same argument still produces an elliptic cusp form of half-integral weight.
However, an analogue of~\cite[Lemma~5.2]{BD22} for half-integral weight fails in low weights because of unary theta series (cf.~\cite[Remark~4.7]{BD22}), and it is an interesting open problem whether the same result holds in higher weights (see~\cite[Remark~5.5]{BD22} and~\cite[p.~18]{Washburn26}).

To prove Theorem~\ref{thm:unit}, we proceed by induction on the degree.
Using Taylor expansions, we lower the degree by one and apply the induction hypothesis to find a suitable nonzero Fourier--Jacobi coefficient.
The claim then follows by applying a classical result on elliptic modular forms (see~\cite[Lemma~2]{Yamana09}) to a nonzero theta component.

This paper is organized as follows.
In Section~\ref{sec:notation-fourier-jacobi}, we fix notation, recall basic facts, and introduce a normalization for general congruence subgroups.
In Section~\ref{sec:theta}, we reduce Fourier--Jacobi coefficients to scalar-valued Jacobi forms, give their theta decomposition, and study the modularity of theta components.
In Section~\ref{sec:fourier-jacobi-index-selection}, we use the Weil representation to select a suitable nonzero theta component.
Sections~\ref{sec:prime-nonvanishing} and~\ref{sec:level-coprime} contain the proofs of Theorems~\ref{thm:main} and~\ref{thm:unit}, respectively.

%%%%%%%%%%%%%%%%%%%%%%%%%%%%%%%%%%%%%%%%%%%%%%%%%%%%%%%%%%%%%%%%%%%%%%%%%%%%%%%%
\section{Notation and preliminaries}\label{sec:notation-fourier-jacobi}

For a unified formulation of Siegel and Hermitian modular forms, we refer to~\cite[\S\S~3, 5]{Shimura00}.
Put $d_K=[K:\mathbb{Q}]$.
Let $\rho$ be the involution of $K$ that is the identity in Case~I and the nontrivial Galois involution of $K/\mathbb{Q}$ in Case~II.
In Case~II, fix an embedding $K\hookrightarrow\mathbb{C}$.
For a commutative ring $R$, we view elements of $R^m$ as column vectors.
Throughout, put $g=n-1$.

For a positive integer $m$, write $\rad(m)$ for the product of the distinct prime factors of $m$ (with $\rad(1)=1$).
For $z\in\mathbb{C}^\times$, we take the principal square root $\sqrt{z}$ with argument in $(-\pi/2,\pi/2]$.
For a Dirichlet character $\chi$ modulo $N$, write $\mathfrak{f}_\chi$ for its conductor and $\chi=\prod_{p\mid N}\chi_p$ for its decomposition by the Chinese remainder theorem.
We regard products of Dirichlet characters as characters modulo the least common multiple of their moduli.
Write $(\frac{\cdot}{\cdot})$ for the Kronecker symbol, and put $\lambda_p=(\frac{\cdot}{p})$ for odd primes $p$ and $\lambda_2=(\frac{8}{\cdot})$.
For a prime $p$, let $\epsilon_p$ be the quadratic character associated with $\mathbb{Q}(\sqrt{p})$.
Then $(\epsilon_p)_p=\lambda_p$.

%%%%%%%%%%%%%%%%%%%%%%%%%%%%%%%%%%%%%%%%%%%%%%%%%%%%%%%%%%%%%%%%%%%%%%%%%%%%%%%%
\subsection{Symmetric and Hermitian matrices}\label{sec:hermitian-matrices}

For a commutative $\mathbb{Q}$-algebra $R$, put $K_R=K\otimes_{\mathbb{Q}}R$ and extend $\rho$ to an $R$-linear involution on $K_R$.
The fixed subring $K_R^\rho$ is naturally identified with $R$.
We identify $K_{\mathbb{R}}$ with $\mathbb{R}$ in Case~I and with $\mathbb{C}$ in Case~II, where $\rho$ acts as complex conjugation.
In Case~II, we have $K_{\mathbb{C}}\simeq\mathbb{C}\times\mathbb{C}$ via $u\otimes v\mapsto(uv,u^\rho v)$, and $\rho$ interchanges the two factors.
For a matrix $A$ over $K_R$, put $A^*={}^tA^\rho$, and write $A^{-*}=(A^*)^{-1}$ when $A$ is invertible.
For $u\in K_R$, put
\[
\Tr(u)=u+u^\rho\in R,\qquad \Nm(u)=uu^\rho\in R
\]
(which are $2u$ and $u^2$ in Case~I).
For $A\in\{K,K_{\mathbb{R}},K_{\mathbb{C}},\OO\}$ and a positive integer $m$, define the set of Hermitian matrices with respect to $\rho$ by
\[
\mathcal{H}_m(A)=\{T\in M_m(A)\mid T^*=T\}.
\]
For $T\in\mathcal{H}_m(A)$ and $u\in A^m$, put $T[u]=u^*Tu\in A^\rho$.
For $T\in\mathcal{H}_m(K_{\mathbb{R}})$, write $T>0$ (resp.\ $T\ge0$) if $T[u]>0$ (resp.\ $T[u]\ge0$) for every nonzero $u\in K_{\mathbb{R}}^m$.
For $\mathscr{S}\subset\mathcal{H}_m(K_{\mathbb{R}})$, write $\mathscr{S}^+$ for the subset of positive definite elements in $\mathscr{S}$.

Define $\delta\in\OO$ and the dual lattice $\OO^\#$ of $\OO$ by
\[
\OO^\#=\{x\in K\mid\Tr(x\OO)\subset\mathbb{Z}\}=\delta^{-1}\OO,\qquad
\delta=
\begin{cases}
2, & \text{Case I},\\
i\sqrt{D}, & \text{Case II}.
\end{cases}
\]
For any $m\ge1$, define the lattice $\Lambda_m$ of semi-integral symmetric matrices (Case~I) or semi-integral Hermitian matrices (Case~II) by
\[
\Lambda_m=\{T\in\mathcal{H}_m(K)\mid T_{ii}\in\mathbb{Z},\ T_{ij}\in\OO^\#\ (i\ne j)\}.
\]
For $T\in\mathcal{H}_m(K)$, we have $T\in\Lambda_m$ if and only if $T[u]\in\mathbb{Z}$ for all $u\in\OO^m$.
In particular, $U^*\Lambda_mU\subset\Lambda_m$ for $U\in M_m(\OO)$, with equality if $U\in\GL_m(\OO)$.

For $T\in\mathcal{H}_m(K)$, define the discriminant of $T$ by
\[
\Delta(T)=D^{\lfloor m/2\rfloor}\det T\in\mathbb{Q}.
\]
Let $T\in\Lambda_m$ and put $A=\delta T\in M_m(\OO)$.
Since $D=(-1)^{d_K-1}\delta^2$, we have
\[
\Delta(T)=(-1)^{(d_K-1)\lfloor m/2\rfloor}\delta^{-(m\bmod 2)}\det A.
\]
For every $\alpha\in\OO$, we have $\alpha\equiv\alpha^\rho\pmod{\delta\OO}$, and $A_{ii}=\delta T_{ii}\in\delta\OO$, so $A\bmod\delta\OO$ is alternating.
Hence $\delta\mid\det A$ when $m$ is odd, and therefore $\Delta(T)\in\OO\cap\mathbb{Q}=\mathbb{Z}$.
The same argument with indeterminates for the coordinates of $T$ in a $\mathbb{Z}$-basis of $\Lambda_m$ shows that $\Delta$ is a polynomial with integer coefficients in these coordinates.

%%%%%%%%%%%%%%%%%%%%%%%%%%%%%%%%%%%%%%%%%%%%%%%%%%%%%%%%%%%%%%%%%%%%%%%%%%%%%%%%
\subsection{Siegel and Hermitian modular forms}\label{sec:hermitian-modular-forms}

Put $J_n=\left(\begin{smallmatrix}0&-I_n\\I_n&0\end{smallmatrix}\right)$.
For a commutative $\mathbb{Q}$-algebra $R$, define the algebraic groups $G_n$ and $G_n^{\mathrm{sim}}$ over $\mathbb{Q}$ by
\begin{align*}
G_n^{\mathrm{sim}}(R)&=\{q\in\GL_{2n}(K_R)\mid q^*J_nq=\nu(q)J_n,\ \nu(q)\in R^\times\},\\
G_n(R)&=\{q\in G_n^{\mathrm{sim}}(R)\mid \nu(q)=\det q=1\}.
\end{align*}
Write $G_n^{\mathrm{sim}}(\mathbb{Q})^+$ for the subgroup of $G_n^{\mathrm{sim}}(\mathbb{Q})$ consisting of elements with $\nu(q)>0$.
For a positive integer $N$, define the modular group $\Gamma^{(n)}(1)$ and its congruence subgroups by
\begin{align*}
\Gamma^{(n)}(1)&=G_n(\mathbb{Q})\cap\SL_{2n}(\OO),\\
\Gamma^{(n)}(N)&=\{\gamma\in\Gamma^{(n)}(1)\mid \gamma\equiv I_{2n}\pmod{N\OO}\},\\
\Gamma_0^{(n)}(N)&=\left\{\begin{pmatrix}A&B\\C&D_0\end{pmatrix}\in\Gamma^{(n)}(1)\;\middle|\; C\equiv 0\pmod{N\OO}\right\}.
\end{align*}
For $\gamma=\left(\begin{smallmatrix}A&B\\C&D_0\end{smallmatrix}\right)\in\Gamma_0^{(n)}(N)$, we have $\det D_0\in\mathbb{Z}$ (see~\cite[Lemma~1.3(2)]{Shimura00} for Case~II) and $(\det D_0,N)=1$.
Define the Borel-type congruence subgroup by
\[
\Gamma_B^{(n)}(N)=\left\{\gamma=\begin{pmatrix}A&B\\C&D_0\end{pmatrix}\in\Gamma_0^{(n)}(N)\;\middle|\; A\bmod N\OO\text{ is lower triangular}\right\}.
\]
In particular, for $n=1$ we have $G_1(\mathbb{Q})=\SL_2(\mathbb{Q})$ and $\Gamma_B^{(1)}(N)=\Gamma_0(N)$.
Since $A^*D_0\equiv I_n\pmod{N\OO}$, the matrix $D_0\bmod N\OO$ is upper triangular and invertible.
The map
\[
\pi_B\colon\Gamma_B^{(n)}(N)\longrightarrow ((\OO/N\OO)^\times)^n,\qquad
\gamma\longmapsto ((D_0)_{11},\ldots,(D_0)_{nn})\bmod N\OO
\]
is a group homomorphism, and its image is
\[
\operatorname{im}\pi_B=\{(t_1,\ldots,t_n)\in((\OO/N\OO)^\times)^n\mid t_1\cdots t_n\in(\mathbb{Z}/N\mathbb{Z})^\times\}.
\]

For a positive integer $m$, put $\mathfrak{H}_m=\mathcal{H}_m(K_{\mathbb{R}})+i\mathcal{H}_m(K_{\mathbb{R}})^+\subset\mathcal{H}_m(K_{\mathbb{C}})$.
Then
\[
\mathfrak{H}_m\simeq
\begin{cases}
\{Z={}^tZ\in M_m(\mathbb{C})\mid \operatorname{Im}Z>0\}, & \text{Case I},\\[2mm]
\left\{Z\in M_m(\mathbb{C})\;\middle|\; \dfrac{Z-{}^t\overline{Z}}{2i}>0\right\}, & \text{Case II}.
\end{cases}
\]
Write $\mathfrak{H}=\mathfrak{H}_1$ for the usual upper half-plane.

For $q=\left(\begin{smallmatrix}A&B\\C&D_0\end{smallmatrix}\right)\in G_n^{\mathrm{sim}}(\mathbb{Q})^+$, define its action on $\mathfrak{H}_n$ and the matrix-valued holomorphic automorphy factor by
\[
qZ=(AZ+B)(CZ+D_0)^{-1},\qquad J(q,Z)=CZ+D_0.
\]
For a $V$-valued holomorphic function $F$ on $\mathfrak{H}_n$, define the slash action by
\[
(F|_\omega q)(Z)=\omega(J(q,Z))^{-1}F(qZ).
\]
A $V$-valued holomorphic function $F$ on $\mathfrak{H}_n$ is called a Siegel (Case~I) or Hermitian (Case~II) modular form of weight $\omega$ for $\Gamma$ if $F|_\omega\gamma=F$ for all $\gamma\in\Gamma$.
When $n=1$, we also require $F$ to be holomorphic at all cusps.
Write $M_\omega(\Gamma)$ for the space of such forms.
For a Dirichlet character $\chi$ modulo $N$, let $M_\omega(\Gamma_0^{(n)}(N),\chi)$ be the space of forms $F\in M_\omega(\Gamma^{(n)}(N))$ satisfying
\[
F|_\omega\gamma=\chi(\det D_0)F
\qquad\left(\gamma=\begin{pmatrix}A&B\\C&D_0\end{pmatrix}\in\Gamma_0^{(n)}(N)\right).
\]

For a character $\vartheta$ of $\operatorname{im}\pi_B$, let $M_\omega(\Gamma_B^{(n)}(N),\vartheta)$ be the space of forms $F\in M_\omega(\Gamma^{(n)}(N))$ satisfying $F|_\omega\gamma=\vartheta(\pi_B(\gamma))F$ for all $\gamma\in\Gamma_B^{(n)}(N)$.
For each $1\le i\le n$, define a Dirichlet character modulo $N$ by
\[
\chi_i(t)=\vartheta(1,\ldots,1,t,1,\ldots,1)\qquad(t\in(\mathbb{Z}/N\mathbb{Z})^\times),
\]
where $t$ is in the $i$-th coordinate.
In Case~I, $\vartheta$ corresponds to the tuple $(\chi_1,\ldots,\chi_n)$ of Dirichlet characters.
Note that if we restrict the character $\gamma\mapsto\chi(\det D_0)$ on $\Gamma_0^{(n)}(N)$ to $\Gamma_B^{(n)}(N)$, then $\chi_i=\chi$ for every $i$.

For a $\mathbb{Z}$-lattice $L\subset\mathcal{H}_n(K)$, write $L^\vee$ for its dual lattice with respect to the pairing $(T,B)\mapsto\tr(TB)$.
Then $\mathcal{H}_n(\OO)^\vee=\Lambda_n$ and $\Lambda_n^\vee=\mathcal{H}_n(\OO)$.
For $B\in\mathcal{H}_n(K)$ and $U\in\SL_n(\OO)$, put
\[
n(B)=\begin{pmatrix}I_n&B\\0&I_n\end{pmatrix}\in G_n(\mathbb{Q}),\qquad
m(U)=\diag(U,U^{-*})\in\Gamma^{(n)}(1),
\]
so that $n(B)Z=Z+B$ and $m(U)Z=UZU^*$.
Put
\[
\mathcal{L}_\Gamma=\{B\in\mathcal{H}_n(\OO)\mid n(B)\in\Gamma\},\qquad
\Lambda_\Gamma=\mathcal{L}_\Gamma^\vee.
\]
Since $\Gamma^{(n)}(N)\subset\Gamma\subset\Gamma^{(n)}(1)$, we have $\Lambda_n\subset\Lambda_\Gamma\subset N^{-1}\Lambda_n$, and hence $\Delta(T)\in N^{-n}\mathbb{Z}$ for all $T\in\Lambda_\Gamma$.
Every $F\in M_\omega(\Gamma)$ is periodic with respect to $\mathcal{L}_\Gamma$, and by the Koecher principle (or holomorphy at all cusps when $n=1$), it has a Fourier expansion
\[
F(Z)=\sum_{0\le T\in\Lambda_\Gamma}a_F(T)\bfe(\tr(TZ)).
\]
We put $a_F(T)=0$ unless $T\in\Lambda_\Gamma$ and $T\ge0$.

For any $q\in G_n^{\mathrm{sim}}(\mathbb{Q})^+$, put $\Gamma_q=q^{-1}\Gamma q\cap\Gamma^{(n)}(1)$.
Choosing positive integers $m_1,m_2$ such that $m_1q,m_2q^{-1}\in M_{2n}(\OO)$, we have $\Gamma^{(n)}(Nm_1m_2)\subset\Gamma_q$, and hence $F|_\omega q\in M_\omega(\Gamma_q)$ for $F\in M_\omega(\Gamma)$.

We call $F\in M_\omega(\Gamma)$ a cusp form if the Fourier expansion of $F|_\omega q$ is supported on positive definite matrices for every $q\in G_n(\mathbb{Q})$.
Write $S_\omega(\Gamma)$ for the space of cusp forms.
The slash action of $G_n^{\mathrm{sim}}(\mathbb{Q})^+$ preserves cuspidality (see~\cite[\S~5.8]{Shimura00}).
Also, for any positive integer $d$, if $F\in M_\omega(\Gamma_0^{(n)}(N),\chi)$, then $F(dZ)\in M_\omega(\Gamma_0^{(n)}(dN),\chi)$.

%%%%%%%%%%%%%%%%%%%%%%%%%%%%%%%%%%%%%%%%%%%%%%%%%%%%%%%%%%%%%%%%%%%%%%%%%%%%%%%%
\subsection{Elliptic modular forms}

We use the standard notation $\Gamma(N)$, $\Gamma_1(N)$, and $\Gamma_0(N)$ for congruence subgroups of $\SL_2(\mathbb{Z})$.
For $\gamma=\left(\begin{smallmatrix}a&b\\c&d\end{smallmatrix}\right)\in\SL_2(\mathbb{Z})$ and $\tau\in\mathfrak{H}$, put $j(\gamma,\tau)=c\tau+d$.
Let $j_\theta(\gamma,\tau)=\theta(\gamma\tau)/\theta(\tau)$ be the automorphy factor of $\theta(\tau)=\sum_{m\in\mathbb{Z}}\bfe(m^2\tau)$ on $\Gamma_0(4)$.
For $w\in\frac{1}{2}\mathbb{Z}$, define the weight-$w$ slash action by
\[
(f|_w\gamma)(\tau)=
\begin{cases}
j(\gamma,\tau)^{-w}f(\gamma\tau), & w\in\mathbb{Z},\\
j_\theta(\gamma,\tau)^{-2w}f(\gamma\tau), & w\in\frac{1}{2}+\mathbb{Z},
\end{cases}
\]
where $\gamma\in\Gamma_0(4)$ in the half-integral weight case.
Explicitly,
\begin{equation}\label{eq:theta-multiplier}
j_\theta(\gamma,\tau)=\left(\frac{c}{d}\right)\varepsilon_d^{-1}j(\gamma,\tau)^{1/2}\qquad(c\ne0),
\end{equation}
where $\varepsilon_d=1$ if $d\equiv1\pmod4$ and $\varepsilon_d=i$ if $d\equiv3\pmod4$, and $j_\theta(\gamma,\tau)=1$ when $c=0$ (see~\cite[(5.5)--(5.6)]{Stromberg13}).
In the half-integral weight case, we only consider congruence subgroups contained in $\Gamma_0(4)$.

Write $M_w(\Gamma)$ and $S_w(\Gamma)$ for the spaces of holomorphic elliptic modular forms and cusp forms of weight $w$ for a congruence subgroup $\Gamma$, respectively.
For $\Gamma\subset\Gamma_0(N)$ and a Dirichlet character $\psi$ modulo $N$, write $M_w(\Gamma,\psi)$ and $S_w(\Gamma,\psi)$ for the spaces of modular and cusp forms satisfying
\[
f|_w\gamma=\psi(d)f\qquad\left(\gamma=\begin{pmatrix}a&b\\c&d\end{pmatrix}\in\Gamma\right).
\]
For an elliptic modular form $f$ of period $1$, write its Fourier expansion as $f(\tau)=\sum_{j\ge0}a_f(j)\bfe(j\tau)$.

We have the character decomposition
\[
M_w(\Gamma_1(H))=\bigoplus_{\psi\bmod H}M_w(\Gamma_0(H),\psi),
\]
and similarly for cusp forms.
We write $b=\sum_\psi b_\psi$ for $b\in M_w(\Gamma_1(H))$.

For $b(\tau)=\sum_{j\ge0}a_b(j)\bfe(j\tau)\in M_w(\Gamma_1(H))$ and a positive integer $m$, put
\[
b^{[m]}(\tau)=\sum_{\substack{j\ge0\\(j,m)=1}}a_b(j)\bfe(j\tau).
\]
By~\cite[Lemma~1]{Yamana09}, we have $(b_\psi)^{[m]}\in M_w(\Gamma_0(Hm^2),\psi)$ for every $\psi$, and hence
\[
b^{[m]}=\left(\sum_\psi b_\psi\right)^{[m]}=\sum_\psi(b_\psi)^{[m]}\in M_w(\Gamma_1(Hm^2)).
\]
In particular, $(b^{[m]})_\psi=(b_\psi)^{[m]}$.

\begin{lemma}\label{lem:yamana}
Let $w\in\frac{1}{2}\mathbb{Z}_{>0}$ and $b(\tau)=\sum_{j\ge0}a_b(j)\bfe(j\tau)\in M_w(\Gamma_1(H))$.
\begin{enumerate}
\item[(i)] Let $m$ be a positive integer.
Suppose that $b_\psi\ne0$ for some character $\psi$ modulo $H$.
In integral weight, assume that $\psi_p$ is primitive for every prime $p\mid(m,H)$.
In half-integral weight, assume that $\psi_p\lambda_p$ is primitive for every prime $p\mid(m,H/4)$.
Then $b^{[m]}\ne0$.
\item[(ii)] Suppose $b\ne0$, and let $d$ be a positive integer such that $a_b(j)\ne0$ implies $d\mid j$.
Then $d\mid H$ (resp.\ $4d\mid H$) in integral (resp.\ half-integral) weight, and $b(\tau/d)\in M_w(\Gamma_1(H/d))$.
Moreover, if $b$ is a cusp form, then so is $b(\tau/d)$.
\end{enumerate}
\end{lemma}

\begin{proof}
For (i), choose a character $\psi$ satisfying the hypothesis.
In integral weight, we have $(m,H/\mathfrak{f}_\psi)=1$.
In half-integral weight, for each prime $p\mid(m,H/4)$ we have $v_p(\mathfrak{f}_{\psi\epsilon_p})=v_p(H)$, so $p\mathfrak{f}_{\psi\epsilon_p}\nmid H$.
By~\cite[Lemma~2(a), (c)]{Yamana09}, we have $(b_\psi)^{[m]}\ne0$, and hence $b^{[m]}\ne0$.

We prove (ii) by induction on $d$.
The case $d=1$ is trivial.
If $d=p$ is prime, then $b^{[p]}=0$, so $(b_\psi)^{[p]}=0$ for every $\psi$.
For any $\psi$ with $b_\psi\ne0$, \cite[Lemma~2]{Yamana09} implies that $p\mid H$ (resp.\ $4p\mid H$) and $b_\psi(\tau/p)\in M_w(\Gamma_1(H/p))$.
Summing over $\psi$ gives $b(\tau/p)\in M_w(\Gamma_1(H/p))$.
For general $d>1$, pick a prime $p\mid d$.
Put $b'(\tau)=b(\tau/p)$.
By the prime case, $p\mid H$ (resp.\ $4p\mid H$) and $0\ne b'\in M_w(\Gamma_1(H/p))$, and $a_{b'}(j)\ne0$ implies $(d/p)\mid j$.
Applying the induction hypothesis to $b'$ and $d/p$ gives $d\mid H$ (resp.\ $4d\mid H$) and $b(\tau/d)=b'(\tau/(d/p))\in M_w(\Gamma_1(H/d))$.
Preservation of cuspidality is clear.
\end{proof}

%%%%%%%%%%%%%%%%%%%%%%%%%%%%%%%%%%%%%%%%%%%%%%%%%%%%%%%%%%%%%%%%%%%%%%%%%%%%%%%%
\subsection{Normalization}\label{sec:rational-similitude-normalization}

To apply Fourier--Jacobi expansions and theta decompositions uniformly to modular forms on general congruence subgroups, we introduce the following normalization.

For $\xi\in\OO^g$, put
\[
U_\xi=\begin{pmatrix}1&0\\\xi&I_g\end{pmatrix}\in\SL_n(\OO).
\]
We say that a modular form $F$ satisfies the normalization condition~\condN{} if:
\begin{enumerate}
\item[(i)] $F|_\omega n(B)=F$ for all $B\in\mathcal{H}_n(\OO)$;
\item[(ii)] $F|_\omega m(U_\xi)=F$ for all $\xi\in\OO^g$.
\end{enumerate}
Note that condition~(i) holds if and only if $F$ has a Fourier expansion of the form
\[
F(Z)=\sum_{0\le T\in\Lambda_n}a_F(T)\bfe(\tr(TZ)).
\]
We say that $F$ satisfies condition~\condNp{} if $F$ satisfies~\condN{} and every $T$ with $a_F(T)\ne0$ is positive definite.

Put
\begin{align*}
R_N&=\diag(1,NI_g)\in M_n(\OO)\cap\GL_n(K),\\
\alpha_N&=\diag(NR_N,R_N^{-1})\in\GL_{2n}(K).
\end{align*}
Since $\alpha_N^*J_n\alpha_N=NJ_n$, we have $\alpha_N\in G_n^{\mathrm{sim}}(\mathbb{Q})^+$ with $\nu(\alpha_N)=N$.

For $F\in M_\omega(\Gamma)$, define its normalization by 
\[
\widetilde{F}=F|_\omega\alpha_N=\omega(R_N)F(NR_NZR_N).
\]
Since $N\alpha_N,N^2\alpha_N^{-1}\in M_{2n}(\OO)$, we have $\widetilde{F}\in M_\omega(\Gamma^{(n)}(N^4))$.
Because $\alpha_N n(B)\alpha_N^{-1}=n(NR_NBR_N)$ and $\alpha_N m(U_\xi)\alpha_N^{-1}=m(U_{N\xi})$ belong to $\Gamma^{(n)}(N)$ for all $B\in\mathcal{H}_n(\OO)$ and $\xi\in\OO^g$, the form $\widetilde{F}$ satisfies~\condN.
Moreover, for $T\in\Lambda_n$ and $T_0=N^{-1}R_N^{-1}TR_N^{-1}$,
\begin{equation}\label{eq:normalized-fourier-expansion}
a_{\widetilde{F}}(T)=\omega(R_N)a_F(T_0),\qquad \Delta(T)=N^{3n-2}\Delta(T_0).
\end{equation}
If $F\in S_\omega(\Gamma)$, then $\widetilde{F}\in S_\omega(\Gamma^{(n)}(N^4))$ and $\widetilde{F}$ satisfies~\condNp.

In general, for a modular form $F$ and $U\in\SL_n(\OO)$, we have
\begin{equation}\label{eq:vector-coefficient-transform}
F|_\omega m(U)=F
\quad\Longleftrightarrow\quad
a_F(U^*TU)=\omega(U^*)a_F(T)\quad(T\in\mathcal{H}_n(K),\ T\ge0).
\end{equation}

%%%%%%%%%%%%%%%%%%%%%%%%%%%%%%%%%%%%%%%%%%%%%%%%%%%%%%%%%%%%%%%%%%%%%%%%%%%%%%%%
\section{Fourier--Jacobi coefficients and theta decomposition}\label{sec:theta}

In this section, we reduce vector-valued Fourier--Jacobi coefficients to scalar-valued Jacobi forms and obtain elliptic modular forms via their theta decompositions.

%%%%%%%%%%%%%%%%%%%%%%%%%%%%%%%%%%%%%%%%%%%%%%%%%%%%%%%%%%%%%%%%%%%%%%%%%%%%%%%%
\subsection{Reduction to scalar-valued Jacobi forms}

Write $Z\in\mathfrak{H}_n$ in block form as
\[
Z=\begin{pmatrix}\tau&z^*\\z&Z'\end{pmatrix},\qquad
\tau\in\mathfrak{H},\quad z\in K_{\mathbb{C}}^g,\quad Z'\in\mathfrak{H}_g.
\]
Put $r_{\mathrm{J}}=\dim_{\mathbb{R}}K_{\mathbb{R}}^g=d_Kg$.
Note that $*$ on $K_{\mathbb{C}}$ is the transpose composed with the $\mathbb{C}$-linear extension of $\rho$, not the usual conjugate transpose.
Hence $z^*$ is a $\mathbb{C}$-linear function of $z$.

For a modular form $F$, we have the Fourier--Jacobi expansion
\[
F(Z)=\sum_{0\le S\in\mathcal{H}_g(K)}\varphi_S(F)(\tau,z)\bfe(\tr(SZ')),
\]
where the $S$-th Fourier--Jacobi coefficient is given by
\begin{equation}\label{eq:fourier-jacobi-expansion}
\varphi_S(F)(\tau,z)=\sum_{a\in\mathbb{Q},\,r\in K^g}
a_F\!\left(\begin{pmatrix}a&r^*\\r&S\end{pmatrix}\right)\bfe(a\tau+\Tr(r^*z))
\end{equation}
and defines a holomorphic function on $\mathfrak{H}\times K_{\mathbb{C}}^g$.

Following~\cite[Proposition~3.4]{BD22} (see also~\cite[Proposition~2.1]{Washburn26}), we pass from vector-valued Fourier--Jacobi coefficients to scalar-valued Jacobi forms.
Since we will change $S$ in Section~\ref{sec:fourier-jacobi-index-selection}, we choose a single linear functional independent of $S$ on a given subset.

Let $F$ be a nonzero modular form satisfying~\condN, and put $\varphi_S=\varphi_S(F)$ for $S\in\Lambda_g^+$.
By~\condN(i), any nonzero term in~\eqref{eq:fourier-jacobi-expansion} has $a\in\mathbb{Z}$ and $r\in(\OO^\#)^g$.

Let $\xi,\zeta\in\OO^g$.
For $T=\left(\begin{smallmatrix}a&r^*\\r&S\end{smallmatrix}\right)$, the congruence transformation $T\mapsto U_\xi^*TU_\xi$ fixes $S$ and sends $(a,r)$ to $(a+\Tr(r^*\xi)+S[\xi],r+S\xi)$.
Since $F$ satisfies~\condN(ii) and $\Tr(r^*\zeta)\in\mathbb{Z}$ for all $r\in(\OO^\#)^g$, we see from~\eqref{eq:vector-coefficient-transform} and~\eqref{eq:fourier-jacobi-expansion} that
\begin{equation}\label{eq:fj-transform}
\varphi_S(\tau,z+\tau\xi+\zeta)=\bfe(-\tau S[\xi]-\Tr(\xi^*Sz))\omega(U_\xi^{-*})\varphi_S(\tau,z).
\end{equation}

Define the embedding $\iota\colon\SL_2(\mathbb{Z})\hookrightarrow\Gamma^{(n)}(1)$ by
\[
\iota\begin{pmatrix}a&b\\c&d\end{pmatrix}
=\begin{pmatrix}
a&0&b&0\\
0&I_g&0&0\\
c&0&d&0\\
0&0&0&I_g
\end{pmatrix}.
\]
For $\gamma=\left(\begin{smallmatrix}a&b\\c&d\end{smallmatrix}\right)\in\SL_2(\mathbb{Z})$, $w\in\mathbb{Z}$, $S\in\mathcal{H}_g(K_{\mathbb{R}})$, and a holomorphic function $\Phi$ on $\mathfrak{H}\times K_{\mathbb{C}}^g$, define the Jacobi slash action of weight $w$ and index $S$ by
\[
(\Phi|_{w,S}\gamma)(\tau,z)
=j(\gamma,\tau)^{-w}\bfe\!\left(-\frac{cS[z]}{j(\gamma,\tau)}\right)
\Phi\!\left(\gamma\tau,\frac{z}{j(\gamma,\tau)}\right).
\]

\begin{lemma}\label{prop:scalarization}
Under condition~\condN, let $\mathcal{S}\subset\Lambda_g^+$ and assume that $\varphi_S\ne0$ for some $S\in\mathcal{S}$.
Then there exist $\kappa\in\mathbb{Z}$ and $\lambda\in V^*$ such that $\phi_S=\lambda\varphi_S$ satisfies
\[
\lambda\varphi_S(F|_\omega\iota(\gamma))=\phi_S|_{\kappa,S}\gamma\qquad(\gamma\in\SL_2(\mathbb{Z}))
\]
and
\[
\phi_S(\tau,z+\tau\xi+\zeta)=\bfe(-\tau S[\xi]-\Tr(\xi^*Sz))\phi_S(\tau,z)\qquad(\xi,\zeta\in\OO^g)
\]
for all $S\in\mathcal{S}$, with $\phi_S\ne0$ for some $S\in\mathcal{S}$.
\end{lemma}

\begin{proof}
Consider the connected solvable algebraic group
\[
B=\left\{\begin{pmatrix}t&v^*\\0&I_g\end{pmatrix}\;\middle|\; t\in\mathbb{C}^\times,\ v\in K_{\mathbb{C}}^g\right\}.
\]
Let $U_B$ and $H_B$ be the subgroups defined by $t=1$ and $v=0$, respectively, so that $B=U_B\rtimes H_B$ and $U_B$ is the unipotent radical of $B$.

Let $W\subset V$ be the smallest $B$-stable subspace containing the values of $\varphi_S$ for all $S\in\mathcal{S}$.
By assumption, $W\ne0$.
Applying the Lie--Kolchin theorem to the dual of the $B$-representation on $W$, we obtain a nonzero functional $\lambda_0\in W^*$ and an algebraic character $\alpha\colon B\to\mathbb{C}^\times$ such that
\[
\lambda_0(\omega(b)x)=\alpha(b)\lambda_0(x)\qquad(b\in B,\ x\in W).
\]
Extend $\lambda_0$ to $\lambda\in V^*$.
If $\lambda\varphi_S=0$ for all $S\in\mathcal{S}$, then every $\varphi_S$ takes values in the proper $B$-stable subspace $\ker\lambda_0$ of $W$, contradicting the minimality of $W$.
Hence $\lambda\varphi_S\ne0$ for some $S\in\mathcal{S}$.

Since $\alpha$ is trivial on $U_B$ and $H_B\simeq\mathbb{C}^\times$, there is an integer $\kappa$ such that
\[
\lambda\omega\begin{pmatrix}t&v^*\\0&I_g\end{pmatrix}x=t^\kappa\lambda x\qquad(x\in W).
\]
As $U_\xi^{-*}\in U_B$, applying $\lambda$ to~\eqref{eq:fj-transform} yields the second identity.

For any $\gamma=\left(\begin{smallmatrix}a&b\\c&d\end{smallmatrix}\right)\in\SL_2(\mathbb{Z})$, put $j=c\tau+d$ and $F^\gamma=F|_\omega\iota(\gamma)$.
By definition of $\iota$,
\[
J=J(\iota(\gamma),Z)=\begin{pmatrix}j&cz^*\\0&I_g\end{pmatrix},\qquad
\iota(\gamma)Z=\begin{pmatrix}\gamma\tau&z^*/j\\z/j&Z'-czz^*/j\end{pmatrix}.
\]
Expanding both sides of $F(\iota(\gamma)Z)=\omega(J)F^\gamma(Z)$ in $Z'$ and comparing coefficients of $\bfe(\tr(SZ'))$, we obtain
\[
\varphi_S(F)\!\left(\gamma\tau,\frac{z}{j}\right)
=\bfe\!\left(\frac{cS[z]}{j}\right)\omega(J)\varphi_S(F^\gamma)(\tau,z).
\]
Since $J\in B$, the function $\varphi_S(F^\gamma)$ also takes values in $W$ for every $S\in\mathcal{S}$.
Applying $\lambda$ to the equality above gives the first identity.
\end{proof}

In the rest of this section, let $M$ be a positive integer and assume that $F$ satisfies~\condN{} and
\[
F\in M_\omega(\Gamma^{(n)}(M))\qquad(\text{resp.\ } M_\omega(\Gamma_B^{(n)}(M),\vartheta)).
\]
In the latter case, condition~\condN{} holds automatically, and we put $\chi=\chi_1$, so that $\chi(t)=\vartheta(t,1,\ldots,1)$ for $t\in(\mathbb{Z}/M\mathbb{Z})^\times$.
Fix $\mathcal{S}\subset\Lambda_g^+$ as in Lemma~\ref{prop:scalarization}, choose $\lambda$ and $\kappa$ given by that lemma, and put $\phi_S=\lambda\varphi_S$ ($S\in\mathcal{S}$) and $A(T)=\lambda a_F(T)$.

In the former case, since $\Gamma_1(M)=\langle\Gamma(M),\left(\begin{smallmatrix}1&1\\0&1\end{smallmatrix}\right)\rangle$, condition~\condN(i) implies that $F|_\omega\iota(\gamma)=F$ for all $\gamma\in\Gamma_1(M)$.
In the latter case, $\pi_B(\iota(\gamma))=(d,1,\ldots,1)\bmod M\OO$, so $F|_\omega\iota(\gamma)=\chi(d)F$ for all $\gamma=\left(\begin{smallmatrix}a&b\\c&d\end{smallmatrix}\right)\in\Gamma_0(M)$.
Hence Lemma~\ref{prop:scalarization} gives
\begin{equation}\label{eq:scalar-jacobi-modularity}
\phi_S|_{\kappa,S}\gamma=\phi_S\quad(\text{resp.\ }\chi(d)\phi_S)
\qquad(\gamma\in\Gamma_1(M)\ (\text{resp.\ }\Gamma_0(M))).
\end{equation}

%%%%%%%%%%%%%%%%%%%%%%%%%%%%%%%%%%%%%%%%%%%%%%%%%%%%%%%%%%%%%%%%%%%%%%%%%%%%%%%%
\subsection{Theta decomposition}

For $S\in\mathcal{S}$, let $\mathscr{L}_S$ be the lattice $S\OO^g$ with the bilinear form $(x,y)_S=\Tr(x^*S^{-1}y)$.
Since $(Su,Su)_S/2=S[u]\in\mathbb{Z}$ for $u\in\OO^g$, this is a positive definite even lattice of rank $r_{\mathrm{J}}$, with dual lattice $\mathscr{L}_S^\vee=(\OO^\#)^g$.
Write its discriminant group as
\[
A_S=\mathscr{L}_S^\vee/\mathscr{L}_S=(\OO^\#)^g/S\OO^g.
\]
Write $[r]$ for the coset of $r\in(\OO^\#)^g$ in $A_S$.
The induced quadratic and bilinear forms are
\[
Q_S([r])=S^{-1}[r]+\mathbb{Z},\qquad B_S([r],[u])=\Tr(r^*S^{-1}u)+\mathbb{Z}.
\]
Thus the discriminant form $(A_S,Q_S)$ of $\mathscr{L}_S$ is a nondegenerate finite quadratic module.
Let $\mathcal{L}_S$ be its level, that is, the smallest positive integer with $\mathcal{L}_S Q_S=0$ (for finite quadratic modules, see~\cite[Definitions~2.5--2.6]{Stromberg13}).
The order of $A_S$ is
\[
|A_S|=[\OO^g:\delta S\OO^g]=D^{d_K(g\bmod 2)/2}\Delta(S)^{d_K}.
\]
Put
\[
L_S=D^{\lfloor n/2\rfloor}\det S=D^{g\bmod 2}\Delta(S).
\]
Since $L_S S^{-1}[u]=-\Delta\left(\begin{smallmatrix}0&u^*\\u&S\end{smallmatrix}\right)\in\mathbb{Z}$ for all $u\in(\OO^\#)^g$, we have $\mathcal{L}_S\mid L_S$.

For each $\mu\in A_S$, define the theta function
\[
\theta_{S,\mu}(\tau,z)=\sum_{\substack{r\in(\OO^\#)^g\\ [r]=\mu}}\bfe\bigl(S^{-1}[r]\tau+\Tr(r^*z)\bigr).
\]
Since $S>0$, this series defines a holomorphic function on $\mathfrak{H}\times K_{\mathbb{C}}^g$.

Identify $\mathscr{L}_S\otimes_{\mathbb{Z}}\mathbb{C}$ with $K_{\mathbb{C}}^g$, and extend $(\cdot,\cdot)_S$ to a $\mathbb{C}$-bilinear form on $K_{\mathbb{C}}^g$.
Then for $r\in(\OO^\#)^g$ and $z\in K_{\mathbb{C}}^g$,
\[
\frac{(r,r)_S}{2}=S^{-1}[r],\qquad
(r,Sz)_S=\Tr(r^*z),\qquad
\frac{(Sz,Sz)_S}{2}=S[z].
\]
Thus $\theta_{S,\mu}(\tau,z)$ is the $\mu$-component of the theta function in~\cite[(7)]{Zemel21} for the positive definite lattice $\mathscr{L}_S$ and $\zeta=Sz$.

For each $\mu\in A_S$, fix a representative $r_{S,\mu}\in(\OO^\#)^g$, and for $j\in\mathbb{Z}_{\ge0}$ put
\[
T_{S,\mu}(j)=\begin{pmatrix}j/L_S+S^{-1}[r_{S,\mu}]&r_{S,\mu}^*\\r_{S,\mu}&S\end{pmatrix}.
\]
Then $\Delta(T_{S,\mu}(j))=j$, and $T_{S,\mu}(j)$ is positive semidefinite (positive definite when $j>0$).

By the second identity of Lemma~\ref{prop:scalarization}, the function $(\tau,\zeta)\mapsto\phi_S(\tau,S^{-1}\zeta)$ satisfies the transformation law of~\cite[(11)]{Zemel21} in the positive definite case.
Hence, by~\cite[Corollary~2.2 and Remark~2.6]{Zemel21} and~\eqref{eq:fourier-jacobi-expansion}, $\phi_S$ has a unique theta decomposition
\begin{align}
\phi_S(\tau,z)&=\sum_{\mu\in A_S}h_{S,\mu}(\tau)\theta_{S,\mu}(\tau,z),\notag\\
h_{S,\mu}(\tau)&=\sum_{j\ge0}c_{S,\mu}(j)\bfe(j\tau/L_S),\qquad c_{S,\mu}(j)=A(T_{S,\mu}(j)),\label{eq:individual-dictionary}
\end{align}
where $A(T)=0$ for $T\notin\Lambda_n$.
In particular, $c_{S,\mu}(j)$ does not depend on the choice of $r_{S,\mu}$.
From~\eqref{eq:individual-dictionary}, we obtain
\begin{align}
c_{S,\mu}(j)\ne0 &\Longrightarrow Q_S(\mu)+j/L_S=0\quad(\text{in }\mathbb{Q}/\mathbb{Z}),\label{eq:support-congruence}\\
c_{S,[r]}(\Delta(T))&=A(T)\qquad\left(T=\begin{pmatrix}a&r^*\\r&S\end{pmatrix}\in\Lambda_n^+\right).\label{eq:theta-coefficient-correspondence}
\end{align}
Also, if $j>0$ and $c_{S,\mu}(j)\ne0$, then $T_{S,\mu}(j)\in\Lambda_n^+$.
When $S$ is fixed, we omit the subscript $S$ and write $L,\mathcal{L},r_\mu,\theta_\mu,h_\mu,c_\mu,T_\mu$.

%%%%%%%%%%%%%%%%%%%%%%%%%%%%%%%%%%%%%%%%%%%%%%%%%%%%%%%%%%%%%%%%%%%%%%%%%%%%%%%%
\subsection{Modularity of theta components}

Let $(A,Q)$ be a nondegenerate finite quadratic module of level $\mathcal{L}$.
Define its signature $\operatorname{sign}(A)\in\mathbb{Z}/8\mathbb{Z}$ by the quadratic Gauss sum
\[
\frac{1}{\sqrt{|A|}}\sum_{x\in A}\bfe(Q(x))=\bfe(\operatorname{sign}(A)/8).
\]
By Milgram's formula (see~\cite[p.~514]{Stromberg13}),
\begin{equation}\label{eq:milgram}
\operatorname{sign}(A_S)\equiv r_{\mathrm{J}}\pmod 8.
\end{equation}

Let $\operatorname{Mp}_2(\mathbb{Z})$ be the metaplectic double cover of $\SL_2(\mathbb{Z})$ (see~\cite[\S~4]{Stromberg13}).
We write its elements as $\widetilde{\gamma}=(\gamma,\mathfrak{j})$, where $\mathfrak{j}$ is a holomorphic function satisfying $\mathfrak{j}^2=j(\gamma,\cdot)$.
Write $\mathsf{T},\mathsf{S}$ for the standard generators of $\SL_2(\mathbb{Z})$ and $\widetilde{\mathsf{T}},\widetilde{\mathsf{S}}$ for their lifts to $\operatorname{Mp}_2(\mathbb{Z})$:
\[
\mathsf{T}=\begin{pmatrix}1&1\\0&1\end{pmatrix},\qquad
\mathsf{S}=\begin{pmatrix}0&-1\\1&0\end{pmatrix},\qquad
\widetilde{\mathsf{T}}=(\mathsf{T},1),\qquad
\widetilde{\mathsf{S}}=(\mathsf{S},\sqrt{\tau}).
\]
Identify the group algebra $\mathbb{C}[A]$ with the space of $\mathbb{C}$-valued functions on $A$.
Write $\varrho_A\colon\operatorname{Mp}_2(\mathbb{Z})\to\GL(\mathbb{C}[A])$ for the Weil representation associated with $(A,Q)$ in~\cite[Definition~5.1]{Stromberg13}, and let $\varrho_A^\vee(\widetilde{\gamma})={}^t(\varrho_A(\widetilde{\gamma})^{-1})$ be its dual representation.
With the bilinear form $B(x,y)=Q(x+y)-Q(x)-Q(y)$, we have
\begin{align}
(\varrho_A^\vee(\widetilde{\mathsf{T}})f)(x)&=\bfe(-Q(x))f(x),\label{eq:weil-T}\\
(\varrho_A^\vee(\widetilde{\mathsf{S}})f)(x)&=\frac{\bfe(\operatorname{sign}(A)/8)}{\sqrt{|A|}}\sum_{y\in A}\bfe(B(x,y))f(y).\label{eq:weil-S}
\end{align}
By~\cite[p.~520]{Stromberg13},
\begin{equation}\label{eq:weil-central-action}
\varrho_A^\vee(I_2,-1)=(-1)^{\operatorname{sign}(A)}I.
\end{equation}
If $\operatorname{sign}(A)$ is odd, then $4\mid\mathcal{L}$ (see~\cite[p.~514]{Stromberg13}).
For $\gamma\in\Gamma(\mathcal{L})$, take an arbitrary lift $\widetilde{\gamma}$ when $\operatorname{sign}(A)$ is even, and take $\widetilde{\gamma}=(\gamma,j_\theta(\gamma,\cdot))$ when $\operatorname{sign}(A)$ is odd.
Then~\cite[Lemma~5.5]{Stromberg13} gives
\begin{equation}\label{eq:weil-principal-congruence}
\varrho_A^\vee(\widetilde{\gamma})=I.
\end{equation}
By~\eqref{eq:weil-central-action} and~\eqref{eq:weil-principal-congruence}, if $\gamma_1,\gamma_2\in\SL_2(\mathbb{Z})$ satisfy $\gamma_1\equiv\gamma_2\pmod{\mathcal{L}}$, then for any lifts $\widetilde{\gamma}_1,\widetilde{\gamma}_2$,
\begin{equation}\label{eq:weil-congruence}
\varrho_A^\vee(\widetilde{\gamma}_1)=\varepsilon\varrho_A^\vee(\widetilde{\gamma}_2)
\qquad\text{for some }\varepsilon\in\{\pm1\}.
\end{equation}
Fix $S\in\mathcal{S}$ and write $\varrho_S=\varrho_{A_S}$.
By~\eqref{eq:milgram} and~\cite[(5)]{Zemel21}, the Weil representation associated with $\mathscr{L}_S$ coincides with $\varrho_S$.

View $\boldsymbol{\theta}=(\theta_\mu)_{\mu\in A_S}$ and $\mathbf{h}=(h_\mu)_{\mu\in A_S}$ as column vectors, and put $w=\kappa-r_{\mathrm{J}}/2$.
Note that $w$ is a half-integer when $n$ is even in Case~I, and an integer otherwise.

For $\gamma=\left(\begin{smallmatrix}a&b\\c&d\end{smallmatrix}\right)\in\SL_2(\mathbb{Z})$ and any lift $\widetilde{\gamma}=(\gamma,\mathfrak{j})$, put $j=j(\gamma,\tau)$.
From the theta decomposition $\phi_S={}^t\mathbf{h}\boldsymbol{\theta}$ and the transformation law of theta functions~\cite[Theorem~1.2]{Zemel21},
\[
\boldsymbol{\theta}\!\left(\gamma\tau,\frac{z}{j}\right)
=\mathfrak{j}(\tau)^{r_{\mathrm{J}}}\bfe\!\left(\frac{cS[z]}{j}\right)\varrho_S(\widetilde{\gamma})\boldsymbol{\theta}(\tau,z),
\]
we obtain
\[
(\phi_S|_{\kappa,S}\gamma)(\tau,z)
=\mathfrak{j}(\tau)^{-2w}\,{}^t\mathbf{h}(\gamma\tau)\varrho_S(\widetilde{\gamma})\boldsymbol{\theta}(\tau,z).
\]
Writing ${}^t\mathbf{h}^\gamma\boldsymbol{\theta}$ for the theta decomposition of $\phi_S|_{\kappa,S}\gamma$, we have
\begin{equation}\label{eq:theta-component-transform}
\mathfrak{j}(\tau)^{-2w}\mathbf{h}(\gamma\tau)=\varrho_S^\vee(\widetilde{\gamma})\mathbf{h}^\gamma(\tau).
\end{equation}
In particular, for $\gamma=\left(\begin{smallmatrix}a&b\\c&d\end{smallmatrix}\right)\in\Gamma_1(M)$ (resp.\ $\Gamma_0(M)$), we have $\mathbf{h}^\gamma=\mathbf{h}$ (resp.\ $\chi(d)\mathbf{h}$) by~\eqref{eq:scalar-jacobi-modularity}, so for any lift $\widetilde{\gamma}=(\gamma,\mathfrak{j})$,
\begin{equation}\label{eq:theta-dual-transform}
\mathbf{h}(\gamma\tau)=\mathfrak{j}(\tau)^{2w}\varrho_S^\vee(\widetilde{\gamma})\mathbf{h}(\tau)
\qquad(\text{resp.\ }\chi(d)\mathfrak{j}(\tau)^{2w}\varrho_S^\vee(\widetilde{\gamma})\mathbf{h}(\tau)).
\end{equation}

\begin{proposition}\label{prop:theta-coefficient-modularity}
Let $S\in\mathcal{S}$.
For each $\mu\in A_S$, we have $h_\mu\in M_w(\Gamma(\mathcal{L})\cap\Gamma_1(M))$, and if $F\in M_\omega(\Gamma_B^{(n)}(M),\vartheta)$, then $h_\mu\in M_w(\Gamma(\mathcal{L})\cap\Gamma_0(M),\chi)$.
If $F$ is a cusp form, then each $h_\mu$ is a cusp form.
\end{proposition}

\begin{proof}
Let $\gamma\in\Gamma(\mathcal{L})\cap\Gamma_1(M)$, or $\gamma\in\Gamma(\mathcal{L})\cap\Gamma_0(M)$ when $F\in M_\omega(\Gamma_B^{(n)}(M),\vartheta)$.
Taking an arbitrary lift $\widetilde{\gamma}=(\gamma,\mathfrak{j})$ in integral weight and $\mathfrak{j}=j_\theta(\gamma,\cdot)$ in half-integral weight, we obtain the required transformation law from~\eqref{eq:weil-principal-congruence} and~\eqref{eq:theta-dual-transform}.

For any $\gamma\in\SL_2(\mathbb{Z})$, put $F^\gamma=F|_\omega\iota(\gamma)$.
Then $F^\gamma\in M_\omega(\Gamma^{(n)}(M))$.
Comparing coefficients of $\bfe(\Tr(r_\mu^*z))$ on both sides of the first identity of Lemma~\ref{prop:scalarization}, we obtain
\[
h_\mu^\gamma(\tau)=\sum_{\substack{x\in M^{-1}\mathbb{Z}\\ x\ge S^{-1}[r_\mu]}}
\lambda a_{F^\gamma}\!\left(\begin{pmatrix}x&r_\mu^*\\r_\mu&S\end{pmatrix}\right)
\bfe\bigl((x-S^{-1}[r_\mu])\tau\bigr).
\]
Taking $\mathfrak{j}=j(\gamma,\cdot)^{1/2}$ in~\eqref{eq:theta-component-transform}, we see that each $j(\gamma,\tau)^{-w}h_\mu(\gamma\tau)$ is a $\mathbb{C}$-linear combination of the components of $\mathbf{h}^\gamma$.
Hence each $h_\mu$ is holomorphic at all cusps, and it is a cusp form if $F$ is a cusp form.
\end{proof}

%%%%%%%%%%%%%%%%%%%%%%%%%%%%%%%%%%%%%%%%%%%%%%%%%%%%%%%%%%%%%%%%%%%%%%%%%%%%%%%%
\subsection{Scaling of theta components}

For each $\mu\in A_S$, define $b_\mu(\tau)=h_\mu(L\tau)=\sum_{j\ge0}c_\mu(j)\bfe(j\tau)$.

\begin{lemma}\label{lem:theta-span}
Let $S\in\mathcal{S}$ and $\mu\in A_S$, and put $H=L\operatorname{lcm}(M,\mathcal{L})$.
\begin{enumerate}
\item[(i)] We have $b_\mu\in M_w(\Gamma_1(H))$.
\item[(ii)] If $F\in M_\omega(\Gamma_B^{(n)}(M),\vartheta)$, then $\mathfrak{f}_{\psi\chi^{-1}}\mid\mathcal{L}$ for every $\psi$ with $(b_\mu)_\psi\ne0$.
\end{enumerate}
If $F$ is a cusp form, then $b_\mu$ is a cusp form.
\end{lemma}

\begin{proof}
For $\gamma=\left(\begin{smallmatrix}a&b\\c&t\end{smallmatrix}\right)\in\Gamma_0(H)\cap\Gamma_1(\mathcal{L})$, put
\[
\beta=\begin{pmatrix}a&Lb\\c/L&t\end{pmatrix}\in\Gamma_0(M)\cap\Gamma(\mathcal{L}).
\]
Then $\beta(L\tau)=L\gamma\tau$ and $j(\beta,L\tau)=j(\gamma,\tau)$.
In half-integral weight, we have $4\mid\mathcal{L}$ and $L=2|A_S|$.
Using~\eqref{eq:milgram} and $\sqrt{2}\,\bfe(-r_{\mathrm{J}}/8)\in\mathbb{Q}(i)\subset\mathbb{Q}(\bfe(1/\mathcal{L}))$, we obtain
\[
\sqrt{L}=\sqrt{2}\,\bfe(-r_{\mathrm{J}}/8)\sum_{x\in A_S}\bfe(Q_S(x))\in\mathbb{Q}(\bfe(1/\mathcal{L})).
\]
Hence the conductor of the quadratic character $(\frac{L}{\cdot})$ divides $\mathcal{L}$.
For $c\ne0$,~\eqref{eq:theta-multiplier} gives
\[
\frac{j_\theta(\beta,L\tau)}{j_\theta(\gamma,\tau)}
=\frac{\left(\frac{c/L}{t}\right)}{\left(\frac{c}{t}\right)}
=\left(\frac{L}{t}\right)=1,
\]
and the same equality holds for $c=0$.

Therefore, in both integral and half-integral weights, $(b_\mu|_w\gamma)(\tau)=(h_\mu|_w\beta)(L\tau)$.
If $\gamma\in\Gamma_1(H)$, then $\beta\in\Gamma(\mathcal{L})\cap\Gamma_1(M)$.
Thus (i) and the preservation of cuspidality follow from Proposition~\ref{prop:theta-coefficient-modularity}.

Now suppose $F\in M_\omega(\Gamma_B^{(n)}(M),\vartheta)$.
By Proposition~\ref{prop:theta-coefficient-modularity},
\[
\sum_\psi\psi(t)(b_\mu)_\psi
=\sum_\psi(b_\mu)_\psi|_w\gamma
=b_\mu|_w\gamma
=\chi(t)b_\mu
=\sum_\psi\chi(t)(b_\mu)_\psi.
\]
Hence, if $(b_\mu)_\psi\ne0$, then $(\psi\chi^{-1})(t)=1$ for all $\gamma\in\Gamma_0(H)\cap\Gamma_1(\mathcal{L})$.
Since $\mathcal{L}\mid H$, taking the lower-right entry gives an isomorphism $\Gamma_0(H)/(\Gamma_0(H)\cap\Gamma_1(\mathcal{L}))\simeq(\mathbb{Z}/\mathcal{L}\mathbb{Z})^\times$.
Thus $\psi\chi^{-1}$ is induced from a character modulo $\mathcal{L}$, which yields (ii).
\end{proof}

%%%%%%%%%%%%%%%%%%%%%%%%%%%%%%%%%%%%%%%%%%%%%%%%%%%%%%%%%%%%%%%%%%%%%%%%%%%%%%%%
\section{Adjoint content and nonvanishing of theta components}\label{sec:fourier-jacobi-index-selection}

In this section, let $M$ be a positive integer, and let $0\ne F\in M_\omega(\Gamma^{(n)}(M))$ satisfy condition~\condNp.
Then $\varphi_S(F)\ne0$ for some $S\in\Lambda_g^+$, and we fix $\lambda$ and $\kappa$ given by Lemma~\ref{prop:scalarization} with $\mathcal{S}=\Lambda_g^+$.

We use congruence transformations and the Weil representation to select a suitable nonzero theta component $h_{S,\mu}$.

%%%%%%%%%%%%%%%%%%%%%%%%%%%%%%%%%%%%%%%%%%%%%%%%%%%%%%%%%%%%%%%%%%%%%%%%%%%%%%%%
\subsection{Adjoint forms and adjoint content}

For $T\in\Lambda_n^+$, define the content of $T$ by
\[
c(T)=\gcd\{T[x]\mid x\in\OO^n\}=\max\{d\in\mathbb{Z}_{>0}\mid T/d\in\Lambda_n\}.
\]
We say that $T$ is primitive if $c(T)=1$.
We have $c(U^*TU)=c(T)$ for all $U\in\SL_n(\OO)$.

For $T\in\Lambda_n^+$, define the adjoint form of $T$ by $T_{\mathrm{adj}}=D^{\lfloor g/2\rfloor}\operatorname{adj}(T)$, where $\operatorname{adj}(T)=(\det T)T^{-1}$.
Putting $A=\delta T\in M_n(\OO)$ and using $D=(-1)^{d_K-1}\delta^2$, we have
\[
T_{\mathrm{adj}}=(-1)^{(d_K-1)\lfloor g/2\rfloor}\delta^{-(g\bmod 2)}\operatorname{adj}(A)\in M_n(\OO^\#).
\]
For each $i$, let $T^{(i,i)}\in\Lambda_g^+$ be the matrix obtained from $T$ by deleting the $i$-th row and the $i$-th column.
Then $(T_{\mathrm{adj}})_{ii}=\Delta(T^{(i,i)})\in\mathbb{Z}$, and since $T_{\mathrm{adj}}>0$, we have $T_{\mathrm{adj}}\in\Lambda_n^+$.

Define the adjoint content of $T\in\Lambda_n^+$ by $c_{\mathrm{adj}}(T)=c(T_{\mathrm{adj}})\in\mathbb{Z}_{>0}$.
As with the usual content, $c_{\mathrm{adj}}(U^*TU)=c_{\mathrm{adj}}(T)$ for all $U\in\SL_n(\OO)$.

\begin{lemma}\label{lem:cofactor-integrality}
For every $T\in\Lambda_n^+$,
\[
c_{\mathrm{adj}}(T)\rad(c_{\mathrm{adj}}(T))\mid D^{n\bmod 2}\Delta(T).
\]
\end{lemma}

\begin{proof}
Put $c=c_{\mathrm{adj}}(T)$ and $E=D^{n\bmod 2}\Delta(T)$.
Since $\det\operatorname{adj}(T)=(\det T)^{n-1}$ and $\lfloor n/2\rfloor+n\lfloor g/2\rfloor=(n-1)(\lfloor n/2\rfloor+(n\bmod 2))$, we obtain
\[
\Delta(T_{\mathrm{adj}})=D^{\lfloor n/2\rfloor+n\lfloor g/2\rfloor}(\det T)^{n-1}=E^{n-1}.
\]
Since $T_{\mathrm{adj}}/c\in\Lambda_n$, we have $E^{n-1}/c^n=\Delta(T_{\mathrm{adj}}/c)\in\mathbb{Z}$, and hence $v_\ell(E)\ge v_\ell(c)+1$ for every prime $\ell\mid c$.
\end{proof}

Let $e_1,\ldots,e_n$ be the standard $\OO$-basis of $\OO^n$.
For $T\in\Lambda_n^+$ and $U\in\SL_n(\OO)$, if $S$ is the lower-right $g\times g$ submatrix of $U^*TU$, then
\begin{equation}\label{eq:cofactor-value}
T_{\mathrm{adj}}[U^{-*}e_1]=((U^*TU)_{\mathrm{adj}})_{11}=\Delta(S),
\end{equation}
and in particular $c_{\mathrm{adj}}(T)\mid\Delta(S)$.

%%%%%%%%%%%%%%%%%%%%%%%%%%%%%%%%%%%%%%%%%%%%%%%%%%%%%%%%%%%%%%%%%%%%%%%%%%%%%%%%
\subsection{Congruence transformations}

Let $\mathcal{B}$ be a $\mathbb{Z}$-basis of $\OO$, and put
\[
\mathcal{X}_n=\{e_i\mid 1\le i\le n\}\cup\{e_i+ue_j\mid 1\le i<j\le n,\ u\in\mathcal{B}\}.
\]
For $T\in\mathcal{H}_n(K)$, we have
\[
T[e_i]=T_{ii},\qquad T[e_i+ue_j]-T[e_i]-\Nm(u)T[e_j]=\Tr(T_{ij}u)\qquad(u\in\mathcal{B}),
\]
and hence $c(T)=\gcd_{x\in\mathcal{X}_n}T[x]$ for $T\in\Lambda_n^+$.

Let $e_{ij}$ be the standard matrix units in $M_n(\OO)$, and for $i\ne j$ write $E_{ij}(z)=I_n+ze_{ij}$ for the elementary matrix.
For each $x\in\mathcal{X}_n$, define $U_x\in\SL_n(\OO)$ as a product of elementary matrices by
\begin{align*}
U_{e_1}&=I_n,\qquad U_{e_i}=E_{i1}(1)E_{1i}(-1)\quad(2\le i\le n),\\
U_{e_i+ue_j}&=E_{ij}(-u^\rho)U_{e_i}\quad(1\le i<j\le n,\ u\in\mathcal{B}).
\end{align*}
Since $E_{ij}(z)^{-*}=E_{ji}(-z^\rho)$, we have $U_x^{-*}e_1=x$ for all $x\in\mathcal{X}_n$.

\begin{lemma}\label{lem:coprime-nonvanishing}
Let $T\in\Lambda_n^+$ with $A(T)\ne0$, and let $T_1\in\Lambda_n^+$ be primitive.
For any positive integer $b$ with $(b,M)=1$, there exists $U\in\SL_n(\OO)$ with $U\equiv I_n\pmod{M\OO}$ such that
\[
A(U^*TU)\ne0,\qquad (T_1[U^{-*}e_1],b)=1.
\]
\end{lemma}

\begin{proof}
Since $T_1$ is primitive, for each prime $p\mid b$ we can choose $x_p\in\mathcal{X}_n$ such that $T_1[x_p]\not\equiv0\pmod p$, and write $U_{x_p}=\prod_{j=1}^{r_p}E_{i_{pj}k_{pj}}(z_{pj})$.
By the Chinese remainder theorem, choose integers $\beta(p)$ such that
\[
\beta(p)\equiv1\pmod p,\qquad \beta(p)\equiv0\pmod q\quad(\text{prime }q\mid b,\ q\ne p),
\]
and put
\[
U(X)=\prod_{p\mid b}\prod_{j=1}^{r_p}E_{i_{pj}k_{pj}}(X\beta(p)z_{pj}),\qquad
P(X)=\lambda\omega(U(X)^*)a_F(T)
\]
(with the empty product when $b=1$), where the involution $\rho$ in $*$ acts coefficientwise and fixes $X$.
Since $\det U(X)=1$, we have $P(X)\in\mathbb{C}[X]$, and $P(0)=\lambda a_F(T)=A(T)\ne0$, so $P\not\equiv0$.
Because $(b,M)=1$, the Chinese remainder theorem gives an integer $t\equiv1\pmod b$ with $t\equiv0\pmod M$ such that $P(t)\ne0$.
Put $U=U(t)$.
Then $U\equiv I_n\pmod{M\OO}$, so $m(U)\in\Gamma^{(n)}(M)$ and hence $A(U^*TU)=P(t)\ne0$ by~\eqref{eq:vector-coefficient-transform}.
Also, for each prime $p\mid b$, we have $U\equiv U_{x_p}\pmod{p\OO}$ and hence $U^{-*}e_1\equiv x_p\pmod{p\OO^n}$.
Thus $T_1[U^{-*}e_1]\equiv T_1[x_p]\not\equiv0\pmod p$.
\end{proof}

\begin{proposition}\label{prop:coprime-normalization}
Let $T\in\Lambda_n^+$ satisfy $A(T)\ne0$.
Then there exists $T_0\in\Lambda_n^+$ with lower-right $g\times g$ submatrix $S$ such that
\begin{align*}
&A(T_0)\ne0,\qquad c_{\mathrm{adj}}(T_0)=c_{\mathrm{adj}}(T),\\
&\Delta(T_0)=\Delta(T),\qquad (\Delta(S)^{(M)},D\Delta(T_0))=(c_{\mathrm{adj}}(T_0))^{(M)}.
\end{align*}
\end{proposition}

\begin{proof}
Put $d=c_{\mathrm{adj}}(T)$, $\Delta=\Delta(T)$, and $T_1=T_{\mathrm{adj}}/d$, so that $T_1$ is primitive.
Applying Lemma~\ref{lem:coprime-nonvanishing} with $b=(D\Delta)^{(M)}$, we obtain $U\in\SL_n(\OO)$ satisfying $A(U^*TU)\ne0$ and $(T_1[U^{-*}e_1],b)=1$.
Put $T_0=U^*TU$ and let $S$ be its lower-right $g\times g$ submatrix.
Then $\Delta(T_0)=\Delta$ and $c_{\mathrm{adj}}(T_0)=d$.
By~\eqref{eq:cofactor-value} we have $\Delta(S)=dT_1[U^{-*}e_1]$, and Lemma~\ref{lem:cofactor-integrality} gives $d^{(M)}\mid(D\Delta)^{(M)}=b$.
Hence
\[
(\Delta(S)^{(M)},D\Delta)
=(\Delta(S),(D\Delta)^{(M)})
=(dT_1[U^{-*}e_1],b)
=(d,b)
=d^{(M)}.\qedhere
\]
\end{proof}

%%%%%%%%%%%%%%%%%%%%%%%%%%%%%%%%%%%%%%%%%%%%%%%%%%%%%%%%%%%%%%%%%%%%%%%%%%%%%%%%
\subsection{Local divisibility and nonvanishing}\label{sec:local-descent}

In this subsection, we fix $S\in\Lambda_g^+$ and put $m=\Delta(S)$.

For a prime $\ell$, put $\mathbb{Z}_{(\ell)}=\{x\in\mathbb{Q}\mid v_\ell(x)\ge0\}$, and for a $\mathbb{Z}$-lattice $\mathscr{M}$, put $\mathscr{M}_{(\ell)}=\mathbb{Z}_{(\ell)}\mathscr{M}$.
Let $A_{S,\ell}$ be the $\ell$-primary part of $A_S$, and with respect to the orthogonal decomposition
\[
A_S=A_{S,\ell}\perp A_S^{(\ell)},\qquad A_S^{(\ell)}=\bigoplus_{p\ne\ell}A_{S,p},
\]
write $\mu_\ell$ for the $\ell$-primary part of $\mu\in A_S$.

When $\ell\mid D$, there is a unique prime ideal $\mathfrak{p}$ of $\OO$ such that $\ell\OO=\mathfrak{p}^{d_K}$.
Fix $\varpi\in\mathfrak{p}\setminus\mathfrak{p}^2$ and put $e_0=2/d_K$.
Then for $z\in K$,
\[
v_\ell(\Nm(z))\in e_0\mathbb{Z}\cup\{+\infty\},\quad
v_\ell(\Nm(\varpi))=e_0,\quad
z\in\OO_{(\ell)}\iff v_\ell(\Nm(z))\ge0.
\]

\begin{lemma}\label{lem:primary-support-exclusion}
Let $\ell\mid L$.
There exists $u\in A_{S,\ell}$ with $Q_S(u)\ne0$ such that for any $T=\left(\begin{smallmatrix}a&r^*\\r&S\end{smallmatrix}\right)\in\Lambda_n^+$ with $\mu=[r]\in A_S$ and $\Delta=\Delta(T)$,
\[
B_S(\mu_\ell,u)\ne0\quad\Longrightarrow\quad
\begin{cases}
v_\ell(c_{\mathrm{adj}}(T))<v_\ell(m), & \ell\mid m,\\
\ell\nmid\Delta, & \ell\nmid m.
\end{cases}
\]
\end{lemma}

\begin{proof}
Since $\ell\mid|A_S|$, we have $A_{S,\ell}\ne\{0\}$, so there exists $w\in A_{S,\ell}$ with $Q_S(w)\ne0$.
If $\ell\nmid D$, put $u=w$.
If $\ell\mid D$, let $\ell^k$ ($k\ge1$) be the order of $Q_S(w)$ and put $u=\varpi^{\lfloor(k-1)/e_0\rfloor}w$.
Then $Q_S(u)=\Nm(\varpi)^{\lfloor(k-1)/e_0\rfloor}Q_S(w)$ is nonzero and has order dividing $\ell^{e_0}$.
In both cases, fix a representative $x\in(\OO^\#)^g$ of $u$.
In the latter case, $-e_0\le v_\ell(S^{-1}[x])\le-1$.

For $T=\left(\begin{smallmatrix}a&r^*\\r&S\end{smallmatrix}\right)\in\Lambda_n^+$, put $y=S^{-1}r$ and $t=a-S^{-1}[r]>0$.
Since $B_S(\mu_\ell,u)=B_S(\mu,u)=\Tr(x^*y)+\mathbb{Z}$ has $\ell$-power order, we have $B_S(\mu_\ell,u)=0$ if and only if $\Tr(x^*y)\in\mathbb{Z}_{(\ell)}$.

Put $\widetilde{C}=T_{\mathrm{adj}}/m$. Then
\[
\widetilde{C}=tT^{-1}=\begin{pmatrix}1&-y^*\\-y&yy^*+tS^{-1}\end{pmatrix},\qquad
Dt=\frac{D^{n\bmod 2}\Delta}{m}.
\]
Suppose $B_S(\mu_\ell,u)\ne0$, and assume that either $\ell\mid m$ and $v_\ell(c_{\mathrm{adj}}(T))=v_\ell(m)$, or $\ell\nmid m$ and $\ell\mid\Delta$.
Since $c_{\mathrm{adj}}(T)\mid m$ by~\eqref{eq:cofactor-value}, we have $v_\ell(c_{\mathrm{adj}}(T))=v_\ell(m)$ in both cases.
If $\ell\mid m$, then Lemma~\ref{lem:cofactor-integrality} gives
\[
v_\ell(Dt)=v_\ell(D^{n\bmod 2}\Delta)-v_\ell(m)=v_\ell(D^{n\bmod 2}\Delta)-v_\ell(c_{\mathrm{adj}}(T))\ge1.
\]
If $\ell\nmid m$, then $\ell\mid\Delta$ implies $Dt=D^{n\bmod 2}\Delta/m\in\ell\mathbb{Z}_{(\ell)}$.
Thus in either case,
\[
\widetilde{C}=\frac{c_{\mathrm{adj}}(T)}{m}\frac{T_{\mathrm{adj}}}{c_{\mathrm{adj}}(T)}\in(\Lambda_n)_{(\ell)},\qquad
Dt\in\ell\mathbb{Z}_{(\ell)}.
\]

If $\ell\nmid D$, then $\widetilde{C}\in(\Lambda_n)_{(\ell)}$ gives $y\in(\delta^{-1}\OO_{(\ell)})^g=\OO_{(\ell)}^g$.
Since $x\in\OO_{(\ell)}^g$ as well, we obtain $\Tr(x^*y)\in\mathbb{Z}_{(\ell)}$, so $B_S(\mu_\ell,u)=0$, a contradiction.

If $\ell\mid D$, then $\widetilde{C}\in(\Lambda_n)_{(\ell)}$ gives $H=yy^*+tS^{-1}\in(\Lambda_g)_{(\ell)}$.
From $Dt\in\ell\mathbb{Z}_{(\ell)}$ we have $v_\ell(Dt\,S^{-1}[x])\ge1-e_0$, and since $\delta x\in\OO^g$ we have $H[\delta x]\in\mathbb{Z}_{(\ell)}$.
Hence $H[\delta x]=\Nm((\delta x)^*y)+Dt\,S^{-1}[x]$ implies $v_\ell(\Nm((\delta x)^*y))\ge1-e_0$.
Because this valuation lies in $e_0\mathbb{Z}\cup\{+\infty\}$, it must be nonnegative.
Therefore $x^*y\in\OO^\#_{(\ell)}$, so $\Tr(x^*y)\in\mathbb{Z}_{(\ell)}$ and $B_S(\mu_\ell,u)=0$, a contradiction.
\end{proof}

Next, we use the Weil representation to find a nonzero theta component satisfying the hypothesis of Lemma~\ref{lem:primary-support-exclusion}.

\begin{lemma}\label{lem:local-support-principle}
Let $\ell$ be a prime with $\ell\nmid M$.
Let $b\in A_S^{(\ell)}$ and $u\in A_{S,\ell}$ with $Q_S(u)\ne0$.
If $h_{x_0+b}\not\equiv0$ for some $x_0\in A_{S,\ell}$, then there exists $x\in A_{S,\ell}$ such that
\[
h_{x+b}\not\equiv0,\qquad B_S(x,u)\ne0.
\]
\end{lemma}

\begin{proof}
Put $A=A_{S,\ell}$ and $L_\ell=\ell^{v_\ell(L)}$.
Since $\ell\nmid M$, the Chinese remainder theorem and the surjectivity of the reduction map on $\SL_2(\mathbb{Z})$ yield $\gamma\in\Gamma(M)$ satisfying
\[
\gamma\equiv\mathsf{S}^{-1}\pmod{L_\ell},\qquad
\gamma\equiv I_2\pmod{\operatorname{lcm}(M,L/L_\ell)}.
\]
The orthogonal decomposition $A_S=A\perp A_S^{(\ell)}$ gives $\varrho_S^\vee=\varrho_A^\vee\otimes\varrho_{A_S^{(\ell)}}^\vee$ under the identification $\mathbb{C}[A_S]\simeq\mathbb{C}[A]\otimes\mathbb{C}[A_S^{(\ell)}]$.
Since the levels of $A$ and $A_S^{(\ell)}$ divide $L_\ell$ and $L/L_\ell$, respectively, \eqref{eq:weil-congruence} gives a constant $C\in\{\pm1\}$ such that, for a lift $\widetilde{\gamma}=(\gamma,\mathfrak{j})$ of $\gamma$,
\[
\varrho_S^\vee(\widetilde{\gamma})=C\,\bigl(\varrho_A^\vee(\widetilde{\mathsf{S}}^{-1})\otimes I\bigr).
\]
Suppose that $h_{x+b}\equiv0$ for all $x\notin u^\perp$, where $u^\perp=\{x\in A\mid B_S(x,u)=0\}$.
By~\eqref{eq:theta-dual-transform} and~\eqref{eq:weil-S}, there exists $C'\in\mathbb{C}^\times$ such that
\[
h_{x+b}(\tau)=C'\mathfrak{j}(\tau)^{-2w}\sum_{y\in u^\perp}\bfe(B_S(x,y))h_{y+b}(\gamma\tau),
\]
so $h_{x+u+b}=h_{x+b}$.
On the other hand,~\eqref{eq:theta-dual-transform} and~\eqref{eq:weil-T} give
\[
h_{x+b}(\tau+1)=\bfe(-Q_S(x)-Q_S(b))h_{x+b}(\tau).
\]
Since $h_{x_0+b}\not\equiv0$, we have $x_0\in u^\perp$.
Comparing $h_{x_0+b}(\tau+1)$ and $h_{x_0+u+b}(\tau+1)$ gives $Q_S(x_0+u)=Q_S(x_0)$, contradicting $Q_S(x_0+u)-Q_S(x_0)=Q_S(u)\ne0$.
\end{proof}

%%%%%%%%%%%%%%%%%%%%%%%%%%%%%%%%%%%%%%%%%%%%%%%%%%%%%%%%%%%%%%%%%%%%%%%%%%%%%%%%
\subsection{Descent on the adjoint content}

\begin{lemma}\label{lem:adj-content-descent}
Let $T\in\Lambda_n^+$ satisfy $A(T)\ne0$.
Then for any prime $\ell\mid c_{\mathrm{adj}}(T)$ with $\ell\nmid M$, there exists $T'\in\Lambda_n^+$ such that
\[
A(T')\ne0,\qquad
c_{\mathrm{adj}}(T')^{(M)}\mid c_{\mathrm{adj}}(T)^{(M)},\qquad
v_\ell(c_{\mathrm{adj}}(T'))<v_\ell(c_{\mathrm{adj}}(T)).
\]
\end{lemma}

\begin{proof}
Put $d=c_{\mathrm{adj}}(T)^{(M)}$.
By Proposition~\ref{prop:coprime-normalization}, choose $T_0=\left(\begin{smallmatrix}a_0&r_0^*\\r_0&S\end{smallmatrix}\right)\in\Lambda_n^+$ such that, with $m=\Delta(S)^{(M)}$ and $\Delta_0=\Delta(T_0)$,
\[
A(T_0)\ne0,\qquad c_{\mathrm{adj}}(T_0)^{(M)}=d,\qquad (m,D\Delta_0)=d.
\]
By Lemma~\ref{lem:cofactor-integrality}, we have $v_p(D\Delta_0)>v_p(d)$ for every prime $p\mid d$, and hence $(m,D\Delta_0)=d$ implies $v_p(m)=v_p(d)$ and $(m/d,D\Delta_0)=1$.

Put $\mu_0=[r_0]\in A_S$ and write $\mu_0=x_0+b$ with $x_0\in A_{S,\ell}$ and $b\in A_S^{(\ell)}$.
By~\eqref{eq:theta-coefficient-correspondence}, $c_{\mu_0}(\Delta_0)=A(T_0)\ne0$, so $h_{x_0+b}\not\equiv0$.
Let $u\in A_{S,\ell}$ be the element given by Lemma~\ref{lem:primary-support-exclusion}.
Applying Lemma~\ref{lem:local-support-principle} to $u$ and $h_{x_0+b}$, we find $x\in A_{S,\ell}$ such that $h_\mu\not\equiv0$ and $B_S(x,u)\ne0$ for $\mu=x+b$.
By~\condNp, we can choose a positive integer $\Delta'$ with $c_\mu(\Delta')\ne0$.
Put $T'=T_\mu(\Delta')\in\Lambda_n^+$.
By~\eqref{eq:individual-dictionary} and Lemma~\ref{lem:primary-support-exclusion},
\begin{align*}
&A(T')=c_\mu(\Delta')\ne0,\qquad \Delta(T')=\Delta',\\
&v_\ell(c_{\mathrm{adj}}(T'))<v_\ell(\Delta(S))=v_\ell(m)=v_\ell(d).
\end{align*}

Put $L_\ell=\ell^{v_\ell(L)}$.
Since $\mu=x+b$ and $\mu_0=x_0+b$, \eqref{eq:support-congruence} gives
\[
\frac{L_\ell(\Delta'-\Delta_0)}{L}+\mathbb{Z}
=-L_\ell\bigl(Q_S(\mu)-Q_S(\mu_0)\bigr)
=-L_\ell\bigl(Q_S(x)-Q_S(x_0)\bigr)=0.
\]
Hence $(L/L_\ell)\mid(\Delta'-\Delta_0)$.
Since $m/d\mid\Delta(S)\mid L$ and $v_\ell(m)=v_\ell(d)$, we have $m/d\mid(L/L_\ell)$, so $\Delta'\equiv\Delta_0\pmod{m/d}$ and therefore $(m/d,D\Delta')=1$.

By~\eqref{eq:cofactor-value} and Lemma~\ref{lem:cofactor-integrality}, we have $c_{\mathrm{adj}}(T')^{(M)}\mid m$ and $c_{\mathrm{adj}}(T')^{(M)}\mid D\Delta'$.
Since $(m/d,D\Delta')=1$, we have $(c_{\mathrm{adj}}(T')^{(M)},m/d)=1$, and hence $c_{\mathrm{adj}}(T')^{(M)}\mid d$.
\end{proof}

Applying Lemma~\ref{lem:adj-content-descent} repeatedly yields the following proposition.
In the case of scalar-valued cusp forms of full level, this extends the existence of primitive Fourier coefficients in~\cite[Theorem~3]{Yamana09} to the adjoint content.

\begin{proposition}\label{prop:adj-primitive-nonvanishing}
There exists $T\in\Lambda_n^+$ such that
\[
A(T)\ne0,\qquad c_{\mathrm{adj}}(T)^{(M)}=1.
\]
\end{proposition}

This leads to the main result of this section.

\begin{proposition}\label{prop:nonzero-theta-selection}
There exist $S\in\Lambda_g^+$ and $\mu\in A_S$ such that
\[
h_{S,\mu}\not\equiv0,\qquad
c_{S,\mu}(j)\ne0\quad\Longrightarrow\quad (j,L_S^{(M)})=1.
\]
\end{proposition}

\begin{proof}
By Propositions~\ref{prop:adj-primitive-nonvanishing} and~\ref{prop:coprime-normalization}, choose $T_0=\left(\begin{smallmatrix}a_0&r_0^*\\r_0&S\end{smallmatrix}\right)\in\Lambda_n^+$ such that $A(T_0)\ne0$ and $(\Delta(S)^{(M)},D\Delta(T_0))=1$.
Put $m=\Delta(S)^{(M)}$, $\Delta_0=\Delta(T_0)$, and $\mu_0=[r_0]\in A_S$.
Then $(m,D\Delta_0)=1$ and $c_{\mu_0}(\Delta_0)=A(T_0)\ne0$ by~\eqref{eq:theta-coefficient-correspondence}.

For each prime $\ell\mid L^{(M)}$ with $\ell\nmid m$, choose $u_\ell\in A_{S,\ell}$ as in Lemma~\ref{lem:primary-support-exclusion}.
Since $h_{\mu_0}\not\equiv0$, applying Lemma~\ref{lem:local-support-principle} successively for these primes $\ell$ yields $\mu\in A_S$ such that
\[
h_\mu\not\equiv0,\qquad B_S(\mu_\ell,u_\ell)\ne0\qquad(\ell\mid L^{(M)},\ \ell\nmid m)
\]
(if no such prime exists, put $\mu=\mu_0$).

Suppose $c_\mu(\Delta)\ne0$.
Applying Lemma~\ref{lem:primary-support-exclusion} to $T_\mu(\Delta)\in\Lambda_n^+$ gives $\ell\nmid\Delta$ for every prime $\ell\mid L^{(M)}$ with $\ell\nmid m$.

Moreover, $\mu$ and $\mu_0$ have the same $p$-primary part for every prime $p\mid m$, so the order of $Q_S(\mu)-Q_S(\mu_0)$ is coprime to $m$.
Since this order also divides $L$, \eqref{eq:support-congruence} gives
\[
\frac{\Delta-\Delta_0}{m}+\mathbb{Z}
=-\frac{L}{m}\bigl(Q_S(\mu)-Q_S(\mu_0)\bigr)=0.
\]
Hence $\Delta\equiv\Delta_0\pmod m$, so $(\Delta,m)=1$, and therefore $(\Delta,L^{(M)})=1$.
\end{proof}

%%%%%%%%%%%%%%%%%%%%%%%%%%%%%%%%%%%%%%%%%%%%%%%%%%%%%%%%%%%%%%%%%%%%%%%%%%%%%%%%
\section{Proof of Theorem~\ref{thm:main}}\label{sec:prime-nonvanishing}

Using the nonzero theta component chosen in Section~\ref{sec:fourier-jacobi-index-selection}, we reduce the proof of Theorem~\ref{thm:main} to the nonvanishing of Fourier coefficients at prime indices for elliptic cusp forms of integral weight.

%%%%%%%%%%%%%%%%%%%%%%%%%%%%%%%%%%%%%%%%%%%%%%%%%%%%%%%%%%%%%%%%%%%%%%%%%%%%%%%%
\subsection{Reduction to elliptic modular forms}

\begin{proposition}\label{prop:elliptic-reduction}
Let $0\ne G\in M_\omega(\Gamma^{(n)}(M))$ satisfy condition~\condNp.
Assume that there exists a positive integer $d$ such that $a_G(T)\ne0$ implies $\Delta(T)_M=d$.
Then there exist a positive integer $H$, a weight $w\in\frac{1}{2}\mathbb{Z}_{>0}$, and a nonzero elliptic modular form
\[
h(\tau)=\sum_{m\ge1}a_h(m)\bfe(m\tau)\in M_w(\Gamma_1(H)),
\]
where $w$ is a half-integer if $r_{\mathrm{J}}$ is odd and an integer otherwise.
Moreover, if $a_h(m)\ne0$, then $(m,H)=1$ and there exists $T\in\Lambda_n^+$ such that
\[
a_G(T)\ne0,\qquad \Delta(T)=dm.
\]
If $G$ is a cusp form, then so is $h$.
\end{proposition}

\begin{proof}
Fix $\lambda$ and $\kappa$ for $G$ as in Section~\ref{sec:fourier-jacobi-index-selection}.
Choose $S\in\Lambda_g^+$ and $\mu\in A_S$ by Proposition~\ref{prop:nonzero-theta-selection}.
Put $H_0=L\operatorname{lcm}(M,\mathcal{L})$ and $w=\kappa-r_{\mathrm{J}}/2$.
By Lemma~\ref{lem:theta-span}(i),
\[
0\ne b_\mu(\tau)=\sum_{j\ge1}c_\mu(j)\bfe(j\tau)\in M_w(\Gamma_1(H_0)).
\]
Since $c_\mu(0)=0$ by~\condNp, we have $w>0$.
By~\eqref{eq:individual-dictionary}, the hypothesis on $G$, and Proposition~\ref{prop:nonzero-theta-selection},
\[
c_\mu(j)\ne0\ \Longrightarrow\ j_M=d,\quad (j,L^{(M)})=1.
\]
In particular, $c_\mu(j)\ne0$ implies $d\mid j$, so Lemma~\ref{lem:yamana}(ii) gives $d\mid H_0$, and putting $H=H_0/d$ yields
\[
0\ne h(\tau)=b_\mu(\tau/d)=\sum_{m\ge1}c_\mu(dm)\bfe(m\tau)\in M_w(\Gamma_1(H)).
\]
Suppose $a_h(m)=c_\mu(dm)\ne0$.
From $(dm)_M=d$ and $(dm,L^{(M)})=1$, we obtain $(m,ML)=1$.
Since every prime factor of $H$ divides $ML$, we have $(m,H)=1$.
Also, $T=T_\mu(dm)\in\Lambda_n^+$ satisfies
\[
\Delta(T)=dm,\qquad 0\ne a_h(m)=c_\mu(dm)=\lambda a_G(T).
\]
If $G$ is a cusp form, then so is $h$ by Lemmas~\ref{lem:theta-span} and~\ref{lem:yamana}(ii).
\end{proof}

%%%%%%%%%%%%%%%%%%%%%%%%%%%%%%%%%%%%%%%%%%%%%%%%%%%%%%%%%%%%%%%%%%%%%%%%%%%%%%%%
\subsection{Completion of the proof}

\begin{proof}[Proof of Theorem~\ref{thm:main}]
The reverse implication is immediate.
Assume that $E_\eta(F)$ holds, and apply the normalization of Section~\ref{sec:rational-similitude-normalization}.
Then $\widetilde{F}\in S_\omega(\Gamma^{(n)}(N^4))$ satisfies~\condNp.
Put $d=N^{3n-2}\eta$.
Then $d$ is a positive integer, and by~\eqref{eq:normalized-fourier-expansion}, $\widetilde{F}$ has a nonzero Fourier coefficient with $\Delta(T)_N=d$.

Put $R=d\rad(N)$.
For $T\in\Lambda_n^+$, we have
\[
\Delta(T)_N=d\quad\Longleftrightarrow\quad (\Delta(T),R)=d.
\]
Define the indicator function $u\colon\Lambda_n/R\Lambda_n\to\{0,1\}$ by $u(T)=\mathbf{1}_{(\Delta(T),R)=d}$, which is well-defined because $\Delta(T)\bmod R$ depends only on $T\bmod R\Lambda_n$.
Put
\[
G(Z)=\sum_{T\in\Lambda_n^+}u(T)a_{\widetilde{F}}(T)\bfe(\tr(TZ)).
\]
Then $G\ne0$, and there exist constants $c_B\in\mathbb{C}$ such that
\[
G(Z)=\sum_{B\in\mathcal{H}_n(\OO)/R\mathcal{H}_n(\OO)}c_B\,\widetilde{F}(Z+B/R).
\]
Since $Rn(\pm B/R)\in M_{2n}(\OO)$, putting $M=N^4R^2$ gives $G\in S_\omega(\Gamma^{(n)}(M))$.
Since $u(U_\xi^*TU_\xi)=u(T)$, we see from~\eqref{eq:vector-coefficient-transform} that $G$ satisfies~\condNp.
Also, $a_G(T)\ne0$ implies $\Delta(T)_M=d$.
Applying Proposition~\ref{prop:elliptic-reduction} to $G$, we obtain $H,w$ and a cusp form
\[
0\ne h(\tau)=\sum_{m\ge1}a_h(m)\bfe(m\tau)\in S_w(\Gamma_1(H)).
\]
By the degree assumption, $r_{\mathrm{J}}$ is even, so $w$ is a positive integer.
Since $a_h(m)\ne0$ implies $(m,H)=1$, $h$ cannot be a $\mathbb{C}$-linear combination of forms $f(\ell\tau)$ with $\ell>1$, $\ell\mid H$, and $f\in S_w(\Gamma_1(H/\ell))$.
Thus~\cite[Lemma~5.2]{BD22} gives
\[
\#\{p\le X\mid p\text{ prime},\ p\nmid H,\ a_h(p)\ne0\}\gg_{F,\eta}\frac{X}{\log X}.
\]
For each prime $p$ counted above, Proposition~\ref{prop:elliptic-reduction} gives $T\in\Lambda_n^+$ with $a_G(T)\ne0$ and $\Delta(T)=dp$.
Put $T_p=N^{-1}R_N^{-1}TR_N^{-1}$.
Then~\eqref{eq:normalized-fourier-expansion} gives
\[
a_F(T_p)=\omega(R_N)^{-1}a_G(T)\ne0,\qquad \Delta(T_p)=N^{-(3n-2)}dp=\eta p.
\]
Excluding finitely many primes gives $\Pi_{F,\eta}(X)\gg_{F,\eta}X/\log X$.
The upper bound follows from Chebyshev's bound.
\end{proof}

\begin{remark}
For Siegel cusp forms of odd degree and full level, Theorem~\ref{thm:main} generalizes~\cite[Theorem~5.1]{BD22} by removing its weight assumption.
For Hermitian cusp forms of full level, Anamby and Das~\cite[Theorem~1]{AD19} treated essentially square-free discriminants in degree $2$ over imaginary quadratic fields of class number $1$.
Theorem~\ref{thm:main} extends this to prime discriminants in every degree $n\ge2$ over arbitrary imaginary quadratic fields via restriction to the special unitary group.
\end{remark}

%%%%%%%%%%%%%%%%%%%%%%%%%%%%%%%%%%%%%%%%%%%%%%%%%%%%%%%%%%%%%%%%%%%%%%%%%%%%%%%%
\section{Proof of Theorem~\ref{thm:unit}}\label{sec:level-coprime}

In this section, we prove Proposition~\ref{prop:positive-definite-existence}, which is more general than Theorem~\ref{thm:unit}.

%%%%%%%%%%%%%%%%%%%%%%%%%%%%%%%%%%%%%%%%%%%%%%%%%%%%%%%%%%%%%%%%%%%%%%%%%%%%%%%%
\subsection{Construction of modular forms of lower degree}

We lower the degree by taking Taylor expansions (see~\cite[Proposition~3.1]{BD22}), noting that $*$ on $K_{\mathbb{C}}$ is $\mathbb{C}$-linear.

\begin{lemma}\label{lem:taylor}
Let $n=g+1\ge2$ and $0\ne F\in M_\omega(\Gamma_B^{(n)}(N),\vartheta)$.
Write
\[
F(Z)=\sum_{a\ge0}\Psi_a(W,z)\bfe(a\tau),\qquad
Z=\begin{pmatrix}\tau&z^*\\z&W\end{pmatrix}.
\]
Choose a nonzero $\Psi_a$, and let $P(W;z)$ be the lowest-degree nonzero homogeneous term in its Taylor expansion at $z=0$.
Then there exists a rational representation $\omega'$ of $\GL_g(K_{\mathbb{C}})$ such that
\[
0\ne P\in M_{\omega'}(\Gamma_B^{(g)}(N),\vartheta'),
\]
where $\vartheta'(t_1,\ldots,t_g)=\vartheta(1,t_1,\ldots,t_g)$.
Moreover, if $a_P(S)\ne0$, then there exists $b$ such that $a_F\!\left(\left(\begin{smallmatrix}a&b^*\\b&S\end{smallmatrix}\right)\right)\ne0$.
\end{lemma}

\begin{proof}
Let $r$ be the homogeneous degree of $P(W;\cdot)$, and let $V'$ be the space of $V$-valued homogeneous polynomials of degree $r$ on $K_{\mathbb{C}}^g$.
Define a rational representation $\omega'$ on $V'$ by
\[
[\omega'(u)Q](\zeta)=\omega(\diag(1,u))Q(u^*\zeta)\qquad(u\in\GL_g(K_{\mathbb{C}}),\ Q\in V').
\]
For $\gamma=\left(\begin{smallmatrix}A&B\\C&D_0\end{smallmatrix}\right)\in G_g(\mathbb{Q})$, put
\[
\widehat{\gamma}=\begin{pmatrix}
1&0&0&0\\
0&A&0&B\\
0&0&1&0\\
0&C&0&D_0
\end{pmatrix}\in G_n(\mathbb{Q})
\]
and $J'=J(\gamma,W)=CW+D_0$.
We obtain
\[
J(\widehat{\gamma},Z)=\begin{pmatrix}1&0\\Cz&J'\end{pmatrix},\qquad
\widehat{\gamma}Z=\begin{pmatrix}\tau-z^*(J')^{-1}Cz&z^*(J')^{-1}\\(J')^{-*}z&\gamma W\end{pmatrix}.
\]
Hence the coefficient of $\bfe(a\tau)$ in $F|_\omega\widehat{\gamma}$ is
\[
\bfe(-az^*(J')^{-1}Cz)\,\omega\!\begin{pmatrix}1&0\\Cz&J'\end{pmatrix}^{-1}\Psi_a(\gamma W,(J')^{-*}z).
\]
The lowest-degree nonzero homogeneous term in its Taylor expansion at $z=0$ is
\[
\omega(\diag(1,J'))^{-1}P(\gamma W;(J')^{-*}z)=(P|_{\omega'}\gamma)(W;z).
\]
In particular, for $\gamma\in\Gamma_B^{(g)}(N)$ we have $\widehat{\gamma}\in\Gamma_B^{(n)}(N)$, and hence $P|_{\omega'}\gamma=\vartheta'(\pi_B(\gamma))P$.

For any $\gamma\in G_g(\mathbb{Q})$, put $F^\gamma=F|_\omega\widehat{\gamma}$ and $P^\gamma=P|_{\omega'}\gamma$.
By the calculation above,
\begin{align*}
P^\gamma(W;z)&=\sum_S a_{P^\gamma}(S)(z)\bfe(\tr(SW))\qquad(a_{P^\gamma}(S)\in V'),\\
a_{P^\gamma}(S)(z)&=\frac{(2\pi i)^r}{r!}\sum_b
a_{F^\gamma}\!\left(\begin{pmatrix}a&b^*\\b&S\end{pmatrix}\right)\bigl(\Tr(b^*z)\bigr)^r.
\end{align*}
Thus if $a_{P^\gamma}(S)\ne0$, then $a_{F^\gamma}\!\left(\left(\begin{smallmatrix}a&b^*\\b&S\end{smallmatrix}\right)\right)\ne0$ for some $b$.
Since $\left(\begin{smallmatrix}a&b^*\\b&S\end{smallmatrix}\right)$ is positive semidefinite, so is $S$.
As $\gamma\in G_g(\mathbb{Q})$ is arbitrary, $P$ is holomorphic at all cusps.
Taking $\gamma=I_{2g}$ gives the final assertion.
\end{proof}

%%%%%%%%%%%%%%%%%%%%%%%%%%%%%%%%%%%%%%%%%%%%%%%%%%%%%%%%%%%%%%%%%%%%%%%%%%%%%%%%
\subsection{Induction on the degree}

Theorem~\ref{thm:unit} follows immediately from the next proposition by putting $m=N$.

\begin{proposition}\label{prop:positive-definite-existence}
Let $n\ge1$ and $0\ne F\in M_\omega(\Gamma_B^{(n)}(N),\vartheta)$.
Let $m$ be a positive integer such that $(m,N)>1$ and $(m,D)=1$.
Assume that for every prime $p\mid(m,N)$ and every $1\le i\le n$, $\chi_{i,p}\lambda_p^{n-i}$ is primitive in Case~I and $\chi_{i,p}$ is primitive in Case~II.
Then there exists $T\in\Lambda_n^+$ such that $a_F(T)\ne0$ and $(\Delta(T),m)=1$.
\end{proposition}

\begin{proof}
We proceed by induction on the degree $n$.

When $n=1$, we have $G_1(\mathbb{Q})=\SL_2(\mathbb{Q})$.
Since $\GL_1(K_{\mathbb{C}})$ is an algebraic torus, $\omega$ decomposes into a direct sum of one-dimensional representations.
Thus we can choose $w\in\mathbb{Z}$ and $\lambda\in V^*$ such that $\lambda F\not\equiv0$ and $\lambda\omega(t)=t^w\lambda$ for $t\in\mathbb{C}^\times$.
Then $b=\lambda F\in M_w(\Gamma_0(N),\chi_1)$.
Since $(m,N)>1$ and the hypothesis implies $\chi_1\ne1$, we have $w>0$, and Lemma~\ref{lem:yamana}(i) gives $b^{[m]}\ne0$.
Hence there exists a positive integer $j$ with $(j,m)=1$ and $a_b(j)\ne0$, so $a_F((j))\ne0$ and $\Delta((j))=j$.

Now let $n\ge2$ and $g=n-1$.
Lemma~\ref{lem:taylor} produces a nonzero form $P\in M_{\omega'}(\Gamma_B^{(g)}(N),\vartheta')$ of degree $g$.
Its associated Dirichlet characters are $\chi_2,\ldots,\chi_n$, and since $g-(i-1)=n-i$, the character hypothesis is preserved.
By the induction hypothesis, there exists $S\in\Lambda_g^+$ such that $a_P(S)\ne0$ and $(\Delta(S),m)=1$.
By the last assertion of Lemma~\ref{lem:taylor}, we have $\varphi_S(F)\ne0$.
Applying Lemma~\ref{prop:scalarization} with $\mathcal{S}=\{S\}$ gives $\lambda$ and $\kappa$ with $\phi_S=\lambda\varphi_S(F)\ne0$, and we choose a nonzero theta component $h_\mu$ of weight $w=\kappa-r_{\mathrm{J}}/2$.
By Lemma~\ref{lem:theta-span}(i),
\[
0\ne b=b_\mu=h_\mu(L\tau)=\sum_{j\ge0}c_\mu(j)\bfe(j\tau)\in M_w(\Gamma_1(H)),\qquad
H=L\operatorname{lcm}(N,\mathcal{L}).
\]

Since $(m,D)=(\Delta(S),m)=1$ and $\mathcal{L}\mid L=D^{g\bmod 2}\Delta(S)$, we have $(L,m)=(\mathcal{L},m)=1$.
Hence $v_p(H)=v_p(N)$ for every prime $p\mid m$, and in particular $(m,H)=(m,N)>1$.
Choose a character $\psi$ modulo $H$ with $b_\psi\ne0$.
By Lemma~\ref{lem:theta-span}(ii), $\mathfrak{f}_{\psi\chi_1^{-1}}\mid\mathcal{L}$, so $(\mathcal{L},m)=1$ implies $\psi_p=\chi_{1,p}$ for every prime $p\mid(m,H)$.
In half-integral weight, we are in Case~I with $n$ even, and $(m,D)=1$ implies $(m,H/4)=(m,H)$.
Since $v_p(H)=v_p(N)$, the hypothesis implies that $\psi_p$ (in integral weight) or $\psi_p\lambda_p$ (in half-integral weight) is primitive for every prime $p\mid(m,H)$.
In integral weight, $(m,H)>1$ implies $\psi\ne1$ and hence $w>0$.
In half-integral weight, $w>0$ is clear.
Therefore Lemma~\ref{lem:yamana}(i) gives $b^{[m]}\ne0$, so there exists a positive integer $j$ with $c_\mu(j)\ne0$ and $(j,m)=1$.
By~\eqref{eq:individual-dictionary},
\[
T_\mu(j)\in\Lambda_n^+,\qquad \Delta(T_\mu(j))=j,\qquad 0\ne c_\mu(j)=\lambda a_F(T_\mu(j)),
\]
so $T=T_\mu(j)$ has the required properties.
\end{proof}

\begin{remark}
In Case~I, for $M_\omega(\Gamma_0^{(n)}(N),\chi)$ with odd level $N>1$ and $n\ge2$, the character condition of Theorem~\ref{thm:unit} is equivalent to both $\chi$ and $\chi\lambda_N$ being primitive.
When $N$ is odd and square-free, the condition $p\mid\mathfrak{f}_{\chi\epsilon_p}$ ($p\mid N$) in~\cite[Theorem~3.1]{Washburn26} for a primitive character $\chi$ is equivalent to the primitivity of $\chi\lambda_N$.
For nonzero cusp forms of odd degree satisfying the above primitivity conditions, Theorems~\ref{thm:main} and~\ref{thm:unit} yield $\Pi_{F,1}(X)\asymp_F X/\log X$ without requiring the level to be square-free or imposing a lower bound on the weight, generalizing~\cite[Theorem~3.2 (More general version)]{Washburn26}.
\end{remark}

\begin{remark}\label{rem:character}
Even for $M_\omega(\Gamma_0^{(n)}(N),\chi)$, the primitivity assumptions in Theorem~\ref{thm:unit} cannot be omitted.
Indeed, for an odd prime $p\nmid D$ and a nonzero scalar-valued cusp form $G$ of full level, $G(pZ)$ is a nonzero cusp form of level $p$ with trivial character, but $E_1(G(pZ))$ does not hold.

Moreover, in Case~I with $n\ge2$, primitivity of $\chi$ alone is not sufficient.
Let $\mathbf{1}$ be the column vector of length $p-1$ with all entries equal to $1$.
Then $Q=pI_{p-1}-\mathbf{1}\,{}^t\mathbf{1}$ is a positive definite even integral symmetric matrix with $\det Q=p^{p-2}$, and since $pQ^{-1}=I_{p-1}+\mathbf{1}\,{}^t\mathbf{1}$, its level is $p$.
Since $(\frac{(-1)^{(p-1)/2}p^{p-2}}{\cdot})=\lambda_p$, we obtain from~\cite[Theorems~3.1, 4.3(2)]{Andrianov95}
\[
\Theta_Q(Z)=\sum_{X\in M_{p-1,n}(\mathbb{Z})}\bfe(\tr({}^tX QXZ)/2)\in M_{(p-1)/2}(\Gamma_0^{(n)}(p),\lambda_p).
\]
Put $F(Z)=G(pZ)\Theta_Q(Z)$.
If $a_F(T)\ne0$, then $T=pU+\frac{1}{2}{}^tXQX$ for some $U\in\Lambda_n^+$ and $X\in M_{p-1,n}(\mathbb{Z})$.
Hence $2T\equiv-({}^tX\mathbf{1}){}^t({}^tX\mathbf{1})\pmod p$, so the rank of $2T$ over $\mathbb{F}_p$ is at most $1$.
This gives $p^{n-1}\mid\det(2T)$, and since $p$ is odd, we have $p^{n-1}\mid\Delta(T)$.
In particular, although $\lambda_p$ is primitive, $E_1(F)$ does not hold.
\end{remark}

%%%%%%%%%%%%%%%%%%%%%%%%%%%%%%%%%%%%%%%%%%%%%%%%%%%%%%%%%%%%%%%%%%%%%%%%%%%%%%%%


\begin{thebibliography}{99}

\bibitem{Anamby24}
P.~Anamby,
\emph{Non-vanishing of theta components of Jacobi forms with level and an application},
Int. J. Number Theory \textbf{20} (2024), no.~2, 549--564.

\bibitem{AD19}
P.~Anamby and S.~Das,
\emph{Distinguishing Hermitian cusp forms of degree $2$ by a certain subset of all Fourier coefficients},
Publ. Mat. \textbf{63} (2019), no.~1, 307--341.

\bibitem{Andrianov95}
A.~N.~Andrianov,
\emph{Symmetries of harmonic theta-functions of integral quadratic forms},
Russian Math. Surveys \textbf{50} (1995), no.~4, 661--700.

\bibitem{BD18}
S.~B\"{o}cherer and S.~Das,
\emph{Petersson norms of not necessarily cuspidal Jacobi modular forms and applications},
Adv. Math. \textbf{336} (2018), 335--376.

\bibitem{BD22}
\bysame,
\emph{On fundamental Fourier coefficients of Siegel modular forms},
J. Inst. Math. Jussieu \textbf{21} (2022), no.~6, 2001--2041.

\bibitem{Saha13}
A.~Saha,
\emph{Siegel cusp forms of degree $2$ are determined by their fundamental Fourier coefficients},
Math. Ann. \textbf{355} (2013), no.~1, 363--380.

\bibitem{SS13}
A.~Saha and R.~Schmidt,
\emph{Yoshida lifts and simultaneous non-vanishing of dihedral twists of modular $L$-functions},
J. Lond. Math. Soc. (2) \textbf{88} (2013), no.~1, 251--270.

\bibitem{Shimura00}
G.~Shimura,
\emph{Arithmeticity in the theory of automorphic forms},
Math. Surveys Monogr., vol.~82,
Amer. Math. Soc., Providence, RI, 2000.

\bibitem{Stromberg13}
F.~Str\"{o}mberg,
\emph{Weil representations associated with finite quadratic modules},
Math. Z. \textbf{275} (2013), no.~1--2, 509--527.

\bibitem{Washburn26}
S.~Washburn,
\emph{Certain Siegel cusp forms with level are determined by their fundamental Fourier coefficients},
Res. Number Theory \textbf{12} (2026), no.~2, Paper No.~46, 18~pp.

\bibitem{Yamana09}
S.~Yamana,
\emph{Determination of holomorphic modular forms by primitive Fourier coefficients},
Math. Ann. \textbf{344} (2009), no.~4, 853--862.

\bibitem{Zagier81}
D.~Zagier,
\emph{Sur la conjecture de Saito--Kurokawa (d'apr\`{e}s H.~Maass)},
S\'{e}minaire de Th\'{e}orie des Nombres, Paris 1979--80,
Progr. Math., vol.~12,
Birkh\"{a}user, Boston, MA, 1981, pp.~371--394.

\bibitem{Zemel21}
S.~Zemel,
\emph{Jacobi forms of indefinite lattice index},
Res. Number Theory \textbf{7} (2021), no.~4, Paper No.~58, 22~pp.

\end{thebibliography}
\end{document}